\documentclass[a4paper,11pt]{amsart}
\usepackage{hyperref}
\usepackage{todonotes}
\hypersetup{colorlinks=true,linkcolor=blue,citecolor=red}
\usepackage{comment}
\usepackage{graphicx}
\usepackage{xcolor}
\usepackage{amssymb}
\usepackage{lmodern}
\usepackage{tikz-cd}
\usepackage{amsmath}

\newcommand{\R}{\mathbb{R}}
\newcommand{\C}{\mathbb{C}}

\newcommand{\Z}{\mathbb{Z}}

\newcommand{\im}{\text{im}}

\newcommand{\del}{\partial}
\newcommand{\dbar}{\overline{\partial}}
\newcommand{\cala}{\mathcal{A}}

\renewcommand{\u}{\mathfrak{u}}
 
\newcommand{\z}{\mathfrak{z}}

\newcommand{\tr}{\operatorname{tr}}
\newcommand{\I}{\operatorname{I}}

\newtheorem{defi}{Definition}[section]
\newtheorem{rmk}{Remark}[section]

\newtheorem{lemma}{Lemma}[section]
\newtheorem{cor}{Corollary}[section]
\newtheorem{prop}{Proposition}[section]
\newtheorem{thm}{Theorem}[section]
\newtheorem*{thm*}{Theorem}

\title{Remarks on geometrically formal manifolds}

\usepackage{anysize}
\marginsize{2cm}{2cm}{2cm}{2cm}

\title[$\del\dbar$-resolutions of finite quotients of balanced non-K\"ahler Calabi-Yau manifolds]{$\del\dbar$-resolutions of finite quotients of balanced non-K\"ahler Calabi-Yau manifolds}

\author{Nunzia Cesarino}
\address[Nunzia Cesarino]{
Dipartimento di Matematica ``G. Vitali''\\
Università degli studi di Modena e Reggio Emilia\\
Via Giuseppe Campi, 213/b, 41125 Modena, Italy}
\email{nunzia.cesarino@unimore.it}

\author{Tommaso Sferruzza}
\address[Tommaso Sferruzza]{Instituto de Matemática, Estatística e Computação Científica \\
Universidade Estadual de Campinas\\
Rua Sérgio Buarque de Holanda, 651, 13083-859, Campinas, SP, Brasil}
\email{tommaso.sferruzza@gmail.com}

\author{Adriano Tomassini}
\address[Adriano Tomassini]{
Dipartimento di Scienze Matematiche, Fisiche e Informatiche\\
Unità di Mate\-matica e Informa\-tica\\
Università degli studi di Parma\\
Parco Area delle Scienze 53/A, 43124 Parma, Italy}
\email{adriano.tomassini@unipr.it}
\date{}
\thanks{The authors are partially supported by GNSAGA of INdAM. The second author was holder of a fully funded INdAM postdoctoral position and he is partially supported by FAPESP grant 2026/05626-5. The third author is partially supported by the Project PRIN 2022 ``Real and Complex Manifolds: Geometry and Holomorphic Dynamics 2022AP8HZ9''.}

\hypersetup{hidelinks}
\allowdisplaybreaks
\makeatletter
\AtBeginDocument{\csletcs{r@thm:calabi-yau-res}{r@lem:calabi-yau-res}}
\AtBeginDocument{\csletcs{r@thm:cyclic-ddbar-triv-can}{r@thm:stability-theorem}}
\AtBeginDocument{%
  \csletcs{b@KS}{b@KasSte}%
  \csletcs{b@Nak}{b@N}%
}

\newcommand{\ReviewSaveCounters}{%
\@for\rvct:=equation,defi,rmk,exa,lemma,cor,prop,thm,conj,question,footnote,enumiv\do{%
\@ifundefined{c@\rvct}{}{\expandafter\edef\csname ReviewSaved@\rvct\endcsname{\number\csname c@\rvct\endcsname}}}}
\newcommand{\ReviewRestoreCounters}{%
\@for\rvct:=equation,defi,rmk,exa,lemma,cor,prop,thm,conj,question,footnote,enumiv\do{%
\@ifundefined{c@\rvct}{}{\setcounter{\rvct}{\csname ReviewSaved@\rvct\endcsname}}}}

\begin{document}

\begin{abstract}
We study resolutions of finite quotients of compact complex manifolds
obtained by successive blow-ups and cyclic quotients. For actions admitting
a good factorization, we prove that the property of being balanced Non-K\"ahler Calabi-Yau and satisfying the $\del\dbar$-lemma is stable under resolution. In particular, the smooth resolution admits a balanced
metric if and only if the initial manifold does. As an application, we revisit and construct new families of compact balanced non-K\"ahler  manifolds with
holomorphically trivial canonical bundle satisfying the
$\del\dbar$-Lemma. We further show that these constructions realize
infinitely many homotopy types, none of which is the homotopy type of a
compact K\"ahler manifold.
\end{abstract}
\maketitle

\tableofcontents

\section{Introduction}
A compact Calabi-Yau manifold is a compact K\"{a}hler manifold $X$ with vanishing real first Chern class $c_{1}(X)\in H^2(X;\R)$. The celebrated Calabi conjecture, proposed in the 1950s and solved by Yau two decades later \cite{Yau}, implies that every K\"{a}hler class on a compact Calabi--Yau manifold contains a unique Ricci-flat K\"{a}hler metric.
The first real Chern class of compact Calabi-Yau manifold is trivial, forcing the canonical bundle $\mathcal{K}_{X}$ to be holomorphically torsion (see, e.g., \cite{Beau}). Moreover, compact Calabi-Yau manifolds share relevant stability properties, as the Calabi-Yau condition is preserved under small deformations and, by the famous Bogomolov-Tian-Todorov lemma, the Kuranishi space of a compact K\"ahler  manifold with holomorphically trivial canonical bundle is smooth.

In the non-K\"{a}hler setting, Tosatti introduced in \cite{Tos} a generalization of compact Calabi-Yau manifolds by considering compact complex manifolds with vanishing first Bott-Chern class $c_1^{BC}(X)=0.$ 
\\Several geometric aspects of non-Kähler Calabi--Yau manifolds have been studied. For instance,
Gill established the global existence and convergence of the Chern-Ricci flow to a Chern-Ricci flat metric on non-K\"ahler Calabi-Yau manifolds \cite{Gill}.
Moreover, balanced metrics \cite{Michelsohn} provide important examples of special Hermitian structures arising naturally on several classes of non-Kähler Calabi-Yau manifolds, see for instance \cite{GS, FuWang, FuYau, GolPro}.\\
\indent Beyond the K\"{a}hler setting, the $\partial\bar{\partial}$-Lemma \cite{DGMS} plays a fundamental role in the study of the topology and cohomology of compact complex manifolds.
It implies the degeneration of the Frölicher spectral sequence at the first page $E_{1}$, the natural identifications of Bott--Chern, Aeppli and Dolbeault cohomology in each bidegree, and the Hodge decomposition of de Rham cohomology, the formality of the de Rham differential graded algebra in the sense of Sullivan \cite{Sull73} and the formality of the Dolbeault differential bigraded algebra in the sense of Neisendorfer and Taylor \cite{NT}. Consequently, the real homotopy type, respectively, Dolbeault homotopy type, of a compact complex manifold satisfying the $\del\dbar$-Lemma is completely determined  by its de Rham cohomology, respectively, its Dolbeault cohomology.

Examples of balanced Calabi-Yau manifolds satisfying the $\del\dbar$-lemma occur among small deformations of solvmanifolds \cite[Theorem~5.2]{FOU15}.
In the case of conifold transitions, Fu, Li and Yau \cite[Corollaries~1.3 and~1.4]{FLY12} proved that the complex manifolds so obtained on connected sums of copies of $S^3\times S^3$ admit balanced metrics but no SKT metrics. For the $\del\dbar$-Lemma on Clemens manifolds we refer to Friedman \cite{FriClemens} and Li \cite{LiClemens}.

Our aim is to construct balanced non-K\"ahler Calabi--Yau manifolds satisfying the $\del\dbar$-Lemma. 
We prove two main results. The first concerns resolutions of finite quotients $X/G$ obtained by successive blow-ups and cyclic quotients: under the assumption of good factorization of the action of $G$ on $X$ (see Definition \ref{def:good-factorization}), the resolution preserves the property of being balanced non-K\"ahler Calabi-Yau and of satisfying the $\del\dbar$-lemma.  
The second result produces an infinite family of fourfolds contructed as resolutions corresponding to a good factorization. They are pairwise  not homotopy equivalent, and none of them has the homotopy type of a compact  K\"ahler manifold.

Resolution of finite quotients has proved to be a fruitful source of examples in complex differential geometry. For instance, in  \cite[Section~6.1]{CG16} the authors construct resolutions of Calabi--Yau threefolds of
Borcea--Voisin type via a two step contruction corresponding to involutions. Moreover, in \cite[Theorems~25 and~27, Example~26]{ASTT}, Angella, Suwa, Tardini and Tomassini considered a quotient of the Iwasawa manifold by a group of order three. By resolving it, they obtained a  balanced non-K\"ahler $\del\dbar$-manifold whose canonical bundle is not  holomorphically trivial.
Furthermore, Kasuya and Stelzig \cite[Theorem~A]{KasSte} constructed a resolution for actions of finite abelian groups of order  $2^r3^s$, and described its double complex up to bigraded quasi-isomorphism.

Let $X$ be a connected compact complex manifold of dimension $n\geq2$. Let 
$G\subseteq\operatorname{Aut}(X)$ be a finite group admitting a good 
factorization as in Definition~\ref{def:good-factorization}.
%The second yields infinitely many fourfolds arising from this construction, 
%no two of which are homotopy equivalent, and none of which is homotopy 
%equivalent to a compact K\"ahler manifold. The study of resolutions of finite quotients has proved to be a fruitful source of examples in complex differential geometry. For instance, Angella, Suwa,
%Tardini and Tomassini \cite[Theorems~25 and~27, Example~26]{ASTT}
%obtained a balanced non-K\"ahler $\del\dbar$-manifold by resolving
%a quotient of the Iwasawa manifold by a group of order three. The canonical bundle of their resolution is not holomorphically
%trivial. On the contrary, in our setting the triviality of the
%canonical bundle is preserved. Furthermore, Kasuya
%and Stelzig \cite[Theorem~A]{KasSte} constructed a resolution for actions of finite abelian groups of order $2^r3^s$, and
%described its double complex up to bigraded quasi-isomorphism.
%Let $X$ be a connected compact complex manifold of dimension $n\geq2$
%and let $G\subseteq\operatorname{Aut}(X)$ be a finite group admitting
%a good factorization as in Definition~\ref{def:good-factorization}.
Following the strategy of \cite[proof of Theorem~A]{KasSte}, we successively blow up fixed loci and take cyclic quotients. In our
setting, the order of each cyclic factor equals the codimension of
its fixed locus, and the generator acts by scalar multiplication in
the normal directions. Denote the successive manifolds by
$X_0=X,X_1,\ldots,X_a$. The resolution $X_a\to X/G$ has the following
properties.

\begin{thm*}[Theorem~\ref{thm:stability-theorem}]
Let $X$ be a connected compact complex manifold of dimension $n\geq2$
and $G\subseteq\operatorname{Aut}(X)$ a finite group. Assume that
$(X,G)$ admits a good factorization as in
Definition~\ref{def:good-factorization}. Then:
\begin{enumerate}
\item If $K_X$ is holomorphically trivial, so is $K_{X_a}$.
\item If $X/G$ and every center $Y_i$ satisfy the $\del\dbar$-Lemma,
then so does $X_a$.
\item If, for some $0\leq j<a$, there exists a real form
$\beta_j\in\mathcal A^{n-2,n-2}(X_j)$ such that
$T_j:=i\del\dbar\beta_j$ is strongly positive and nonzero,
then $X_a$ admits no SKT metric. In particular, $X_a$ is not K\"ahler.
\item $X_a$ admits a balanced metric if and only if $X$ does.
\end{enumerate}
\end{thm*}

In particular, when $X$ is complex parallelisable and is not a torus,
every smooth compact resolution of $X/G$ admits balanced metrics and
no SKT metrics (Corollary \ref{cor:parallelisable-balanced}).

In the second part of the paper, we construct explicit families of balanced non-K\"ahler Calabi-Yau manifolds which satisfy the $\del\dbar$-lemma. In particular, we first revisit the construction of the resolution of a finite quotient of the Iwasawa manifold presented in \cite{ST22} (see Theorem \ref{thm:5.1}).

Then, we apply our machinery to resolve finite quotients of a family of complex parallelisable Nakamura manifolds, obtaining compact complex manifolds diffeomorphic to suspensions of Kummer surfaces, as in the work of Qin and Wang \cite{QW18} and of Fino, Grantcharov, and Verbitsky \cite{FGV25} (see Theorem \ref{thm:5.2}).

Finally, we produce smooth compact complex fourfolds as resolutions of finite quotients of a family of compact complex parallelizable solvmanifolds studied in \cite{ST1,LRT26}.
\begin{thm*}[Theorem~\ref{thm:5.3} and
Proposition~\ref{prop:resolution-homotopy-types}]
For every integer $n\geq1$ there exists a compact complex fourfold
$\tilde X_n$, obtained by resolving the quotient of a complex Heisenberg
bundle over an elliptic curve by a cyclic group of order four, with the
following properties.
\begin{enumerate}
\item $\tilde X_n$ has holomorphically trivial canonical bundle,
satisfies the $\del\dbar$-Lemma, and admits a balanced metric but no SKT
metric.
\item $\pi_1(\tilde X_n)\simeq\Z^2$, and $\tilde X_n$ is homotopy
equivalent to $\tilde X_m$ if and only if $n=m$.
\item $\tilde X_n$ is not homotopy equivalent to any compact K\"ahler
manifold.
\end{enumerate}
\end{thm*}

After the preliminaries in Sections~2 and~3, we prove
these results in Section~4 and apply them to three families of examples
in Section~5.
In Subsection~\ref{subsec:homotopy} we show that
the resolutions in each of the last two families have pairwise
distinct homotopy types, which for the threefolds is due to
\cite{QW18}. The Appendix gives the Bott-Chern cohomology of the
fourfold in Section~5.3.

\vspace{0.5 cm}
\noindent {\em Acknowledgements.} The authors would like to thank the Rényi Institute in Budapest for its warm hospitality on the occasion of the conference ``Focused workshop on cohomological and metric properties of Hermitian and symplectic manifolds" (23--27 February 2026), during which most of the present paper was produced.

\section{Preliminaries}
A complex manifold $X$ is a pair $(M,J)$, where $M$ is a smooth real $2n$-dimensional manifold and $J$ is a complex structure on $M$, that is, a $(1,1)$-tensor satisfying $J^2=-id_{\Gamma(TM)}$ and the \emph{integrability condition}:
$$
N_J(U,V)=[JU,JV]-[U,V]-J[JU,V]-J[U,JV]=0,\qquad U,\,V\in \Gamma(TM).
$$ 
The presence of $J$ induces a natural bigrading on the space of differential forms $\mathcal{A}^{\bullet}_{\mathbb{C}}(X)$, as 
\begin{equation*}
    \mathcal{A}_{\mathbb{C}}^{\bullet}(X)=\bigoplus_{p+q=\bullet} \mathcal{A}^{p,q}(X)
\end{equation*}
where $\mathcal{A}^{p,q}(X)$ denotes the space of $(p,q)$-forms on $X$. Accordingly, the exterior derivative $d$ acts on $(p,q)$-forms as
$$
d:{\mathcal A}^{p,q}(X)\to  {\mathcal A}^{p+1,q}(X)\oplus {\mathcal A}^{p,q+1}(X)
$$
so that $d$ decomposes into
$$
d=\del+\dbar,
$$
and the differential operators $\del,\dbar$ satisfy the following conditions:
$$
\del^2=0,\quad \dbar^2=0,\qquad \del\dbar+\dbar\del=0.
$$
Consequently, the {\em Dolbeault}, {\em Bott-Chern} and {\em Aeppli} cohomology groups of the complex manifold $X$ are defined, respectively, as
$$
H_{\dbar}^{\bullet,\bullet}(X):=\frac{\ker\dbar\cap \mathcal{A}^{\bullet,\bullet}(X) }{\im\,\dbar \cap \mathcal{A}^{\bullet,\bullet}(X)},
$$
$$
H_{BC}^{\bullet,\bullet}(X):=\frac{\ker \del \cap \ker\dbar\cap \mathcal{A}^{\bullet,\bullet}(X)}{\im\, \del\dbar\cap \mathcal{A}^{\bullet,\bullet}(X)},
$$
$$
H_{A}^{\bullet,\bullet}(X):=\frac{\ker \del\dbar\cap \mathcal{A}^{\bullet,\bullet}(X)}{(\im\, \del+\im\, \dbar)\cap \mathcal{A}^{\bullet,\bullet}(X)}.
$$

According to \cite[Lemma 5.15]{DGMS}, a compact complex manifold $X$ is said to \emph{satisfy the $\del\dbar$-Lemma} if $$\ker\del\cap \ker \dbar \cap \im d= \im \del\dbar,$$
or, equivalently, in the diagram
\[
\begin{tikzcd}
& H_{BC}^{p,q}(X)\ar[dr] \ar[d] \ar[dl] &\\
H_{\dbar}^{p,q}(X) \ar[dr]&\ar[d] H_{dR}^{p+q}(M;\C) & \ar[dl] H_{\del}^{p,q}(X) &\\
 & H_A^{p,q}(X) &
\end{tikzcd}
\]
the natural map $H_{BC}^{p,q}(X)\to H_{\dbar}^{p,q}(X)$ is injective. This turns out to be equivalent to say that all the outer maps in the diagram and the map
\[
\bigoplus_{p+q=l}H_{BC}^{p,q}(X)
\longrightarrow H_{dR}^{l}(X;\C),\qquad
([\alpha^{p,q}]_{BC})_{p+q=l}\longmapsto
\left[\sum_{p+q=l}\alpha^{p,q}\right]_{dR},
\]
are isomorphisms
\cite[Remark 5.16]{DGMS}.

Let $g$ be a Hermitian metric on a compact complex $n$-dimensional manifold $X=(M,J)$. We denote by $\omega$ the associated fundamental form and by $\Omega$ the standard volume form, respectively defined by
\begin{equation*}
\omega(U,V):=g(JU,V),\quad U,\,V\in \Gamma(TM),\qquad \Omega=\frac{\omega^{n}}{n!}.
\end{equation*}
 If $\omega$ satisfies $\del\dbar\omega=0,$ the Hermitian metric $g$ is said to be \emph{strong K\"{a}hler with torsion}, or shortly \emph{SKT} \cite{Bis,Str}.  A Hermitian metric is called \emph{balanced} \cite{Michelsohn} if $d\omega^{n-1}=0$ .
By Michelsohn's root theorem \cite{Michelsohn}, every smooth strictly
positive $(n-1,n-1)$-form on an $n$-dimensional complex manifold,
$n\geq2$, is the $(n-1)$-st power of a unique Hermitian form.
Thus it suffices to find such a form which is $d$-closed.

A compact complex manifold $X$ is \emph{complex parallelisable} \cite{Wang} if it has trivial holomorphic tangent bundle. Equivalently, $X$ is complex parallelisable if it is biholomorphic to a complex coset
space $G/D$ of a complex Lie group $G$ by a discrete subgroup $D$ \cite[Theorem 1]{Wang}. If, in addition, $G$ is solvable or nilpotent, the corresponding compact complex manifold $X$ is called a \emph{complex parallelisable solvmanifold} or \emph{complex parallelisable nilmanifold}, respectively. In the examples of Section~5 the complex Lie group $G$ is
non-abelian, so that $X$ is not a complex torus.

\section{Complex orbifolds}
In this section, we briefly recall the main facts about complex orbifolds and their cohomologies, focusing on complex orbifolds of global quotient type. We begin by recalling the notion of a complex orbifold (see, e.g., \cite{Joyce}).
\begin{defi}
A complex orbifold of complex dimension $n$ is a singular complex manifold $\hat{X}$ endowed with an atlas of compatible charts such that each $p\in\hat{X}$ has a neighborhood biholomorphic to a quotient
\[
\frac{U_p}{G_p},
\]
where $U_p\subset\mathbb{C}^n$ is an open neighborhood of the origin and $G_p\subset\mathrm{GL}(n,\mathbb{C})$ is a finite group acting linearly on $U_p$, with the origin corresponding to $p$.
\end{defi}
The singular locus of $\hat{X}$ is the set
\[
S=\{p\in\hat{X}\mid G_p\neq\{1\}\}.
\]
We will always assume that $S$ has complex codimension at least $2$. Its complement $\hat{X}\setminus S$ is a complex manifold of dimension $n$.

The space $\mathcal{A}^{m}(\hat{X})$ of differential $m$-forms consists of the forms given by $G_p$-invariant $m$-forms on the charts $U_p$, compatible with the changes of charts. The space of complex forms decomposes as
\[
\mathcal{A}^{m}_{\mathbb{C}}(\hat{X})=\bigoplus_{p+q=m}\mathcal{A}^{p,q}(\hat{X}),
\]
where $\mathcal{A}^{p,q}(\hat{X})$ is the space of $(p,q)$-forms on $\hat{X}$, and accordingly $d=\del+\dbar$. Therefore, the \emph{Dolbeault}, \emph{Bott-Chern} and \emph{Aeppli orbifold cohomologies} can be defined as in the smooth case, denoted respectively by $H_{\dbar}^{p,q}(\hat{X})$, $H_{BC}^{p,q}(\hat{X})$ and $H_{A}^{p,q}(\hat{X})$. A complex orbifold is said to \emph{satisfy the $\del\dbar$-Lemma} if the natural map
\[
H_{BC}^{p,q}(\hat{X})\to H_{\dbar}^{p,q}(\hat{X})
\]
is injective for every $p,q$.

A simple way to construct complex orbifolds is to consider the effective action of a finite group $G$ of biholomorphisms on a complex manifold $X$. We denote the set of points fixed by nontrivial elements by
\[
\mathrm{Fix}(G)=\bigcup_{1\neq g\in G}\{p\in X: g(p)=p\}.
\]
Then, the quotient $\hat{X}=X/G$ is a complex orbifold of \emph{global quotient type}, namely the orbifold structure is induced by a global group action, see \cite{Boc}, and its singular locus is the image of $\mathrm{Fix}(G)$. In this case, the orbifold forms on $X/G$ are precisely the $G$-invariant forms on $X$. Averaging over $G$ gives
\[
H_\sharp^{p,q}(X/G)\simeq H_\sharp^{p,q}(X)^G,
\qquad \sharp\in\{\dbar,BC,A\},
\]
and similarly for de Rham cohomology. By a resolution of $X/G$ we mean a proper bimeromorphic map from a complex manifold to the underlying complex space.

\section{Resolution techniques for a class of complex orbifolds}\label{sec:techniques}

We start by setting the notation and recalling some standard facts in blow-up geometry (for further details see, e.g., \cite{GH}). We will always denote by $X$ a complex manifold of complex dimension $n$ and by $Y$ a compact complex submanifold of $X$ of complex dimension $r$ and complex codimension $k:=n-r\geq 2$. Let $N_{Y|X}$ be the normal bundle of $Y$ in $X$, with fibers $(N_{Y|X})_p=T_pX/T_pY$. As a set, the blow-up of $X$ along $Y$ is
\[
Bl_YX=(X\setminus Y)\cup E,\qquad E:=\mathbb{P}(N_{Y|X}),
\]
where $E$ is the exceptional divisor. The projection $\pi\colon Bl_YX\to X$ is the identity on $X\setminus Y$ and $\pi(p,[l])=p$ on $E$.

The structure of complex manifold on $Bl_YX$ is described locally as follows. Set $\Delta:=\{z\in\C^n:|z|<1\}$. Let us fix $p\in Y$ and a local holomorphic chart $(U,\phi\colon U\to\Delta)$ around $p$ in $X$ such that $V:=\phi(U\cap Y)=\{z\in\Delta: z_{r+1}=\dots=z_n=0\}$. Then, the local model of $Bl_YX$ is
\[
\tilde{\Delta}=\{(z,[l_{r+1}:\dots:l_n])\in\Delta\times\mathbb{CP}^{k-1}: l_iz_j=l_jz_i,\ i,j=r+1,\dots,n\},
\]
with projection $\pi|_{\tilde{\Delta}}(z,[l])=z$. In particular, $\pi|_{\tilde{\Delta}}$ is a biholomorphism over $\Delta\setminus V$ and $E$ is locally given by
\[
\pi|_{\tilde{\Delta}}^{-1}(V)=V\times\mathbb{CP}^{k-1},
\]
where $[l_{r+1}:\dots:l_n]$ corresponds to the normal direction $\big[\sum_{j=r+1}^n l_j\frac{\partial}{\partial z_j}\big]$. Varying $p\in Y$, these local models glue together canonically.

Let $\psi\in\mathrm{Aut}(X)$ act as the identity on $Y$. Then $d\psi_p$ induces an automorphism of $(N_{Y|X})_p$, still denoted by $d\psi_p$, and $\psi$ lifts to a unique $\tilde\psi\in\mathrm{Aut}(Bl_YX)$ such that $\pi\circ\tilde\psi=\psi\circ\pi$, see \cite[Proposition 2.1]{Aba00}. Explicitly,
\[
\tilde\psi=\psi\ \text{ on } X\setminus Y,\qquad \tilde\psi(p,[l])=\big(p,[d\psi_p(l)]\big)\ \text{ on } E.
\]

\begin{lemma}\label{lemma:blow-up}
Let $X$ be a compact complex $n$-dimensional manifold. Let $\psi\in \text{Aut}(X)$ a biholomorphism such that $Y:=Fix_{\psi}\neq \emptyset$ and, near $Y$,  it can be written locally as
$$
\psi(z_1,\dots,z_n )=(z_1, \dots, z_{n-k}, e^{2\pi i/k}z_{n-k+1},\dots, e^{2\pi i/k} z_n ), \quad k\geq 2,
$$
with $\dim_\C Y=n-k=:r$. Let $\pi\colon Bl_YX \rightarrow X$ be the blow-up of $X$ along $Y$ and let $\tilde{\psi}$ the induced action of $\psi$ on $Bl_YX$. Then, the following hold
\begin{enumerate}
    \item $\tilde{\psi}$ fixes the exceptional divisor.
    \item A form $\pi^*\alpha\in\mathcal{A}^{\bullet,\bullet}(Bl_YX)$ is $\tilde{\psi}$ invariant if and only if $\alpha\in\mathcal{A}^{\bullet,\bullet}(X)$ is $\psi$-invariant.
    \item The first Chern class $\zeta$ of the tautological line bundle $\mathcal{O}_{E}(-1)$ of $E$ is $\tilde{\psi}$-invariant.
    \item The action of $\tilde\psi$ on
\[
H_{BC}^{p,q}(E)=
\bigoplus_{j=0}^{k-1}\zeta^j\wedge
(\pi|_E)^*H_{BC}^{p-j,q-j}(Y)
\]
is trivial. 
\end{enumerate}
\begin{proof}
\noindent (1) For every $p\in Y$, we fix as above a local chart such that $\phi_U(U\cap Y)=:V=\{z_{r+1}=\dots=z_n=0\}.$ Then, by assumption $\psi(z_1,\dots,z_r,z_{r+1},\dots, z_n)=(z_1,\dots, z_r,e^{2\pi i/k}z_{r+1}, \dots, e^{2\pi i/k}z_{n})$.  Hence, for $p\in Y$, the differential $d\psi_p$ restricts to the identity on $T_pY$ and induces multiplication by $e^{2\pi i/k}$ on $(N_{Y|X})_p=T_pX/T_pY$. As a result,
\begin{align}\label{tilde_psi_induced}
\tilde{\psi}((z_1,\dots, z_r,0,\dots,0),[l_{r+1}:\dots :l_n])&=((z_1,\dots, z_r,0,\dots ,0),[d\psi_p(l_{r+1},\dots,l_{n})])\\
&=((z_1,\dots, z_r,0,\dots,0),[e^{2\pi i/k}l_{r+1}:\dots :e^{2\pi i/k}l_n])\nonumber\\
&=((z_1,\dots, z_r,0,\dots,0),[l_{r+1}:\dots :l_n]).\nonumber
\end{align}
It follows immediately that every point $((z_1,\dots,z_r,0,\dots,0),[l_{r+1}:\dots :l_n])\in \pi^{-1}(V)$ is fixed by $\tilde{\psi}$.

\noindent (2) Since $\psi\circ \pi=\pi\circ \tilde{\psi}$, also $\pi^*\circ \psi^*=\tilde{\psi}^*\circ \pi^*$. Now, if $\tilde{\psi}^*(\pi^*\alpha)=\pi^*\alpha$, then
\[
\pi^*(\psi^*\alpha)=(\pi^*\circ \psi^*)\alpha=(\tilde{\psi}^*\circ\pi^*)\alpha=\pi^*\alpha,
\]
but $\pi^*$ is injective, so $\psi^*\alpha=\alpha$. Conversely, if $\psi^*\alpha=\alpha$ then
\[
\tilde{\psi}^*(\pi^*\alpha)=(\tilde{\psi}^*\circ \pi^*)\alpha=(\pi^*\circ \psi^*)\alpha=\pi^*(\psi^*\alpha)=\pi^*\alpha.
\]
\noindent (3)--(4) The decomposition follows from the projective bundle formula
for $E=\mathbb P(N_{Y|X})$ \cite[Lemma~4 and Proposition~5]{StelzigBlowup}. By (1), $\tilde\psi|_E=\mathrm{id}_E$,
so $\tilde\psi$ fixes every class on $E$, in particular
$\zeta=c_1^{BC}(\mathcal O_E(-1))$.

\end{proof}
\end{lemma}

We describe here a useful method of constructing new compact complex manifolds as resolutions of complex orbifolds. The procedure arises from the following definition.

\begin{defi}\label{def:good-factorization}
Let $X$ be a connected compact complex manifold of complex dimension $n$, and let $G\subseteq\operatorname{Aut}(X)$ be a finite group. We say that the pair $(X,G)$ admits a {\em good factorization} if there exists a normal series
\[
\{1\}=G_0\subset G_1\subset\cdots\subset G_a=G,
\qquad G_i\trianglelefteq G,
\]
satisfying the following
conditions.
\begin{enumerate}
\item Each factor $H_i:=G_i/G_{i-1}$ is cyclic of order $k_i\geq2$, with a chosen generator $\psi_i$. Starting with $X_0:=X$
and its $Q_0:=G$-action, set recursively
\[
Q_i:=G/G_i,\qquad
Y_i:=\operatorname{Fix}_{H_i}(X_{i-1})
    =\operatorname{Fix}_{\psi_i}(X_{i-1}),
\]
\[
B_i:=\operatorname{Bl}_{Y_i}X_{i-1},
\qquad
X_i:=B_i/\langle\tilde{\psi}_i\rangle,
\]
where $H_i$ acts on $X_{i-1}$ as a subgroup of $Q_{i-1}$, $\tilde{\psi}_i$ is the lift of $\psi_i$ to $B_i$, and $X_i$ carries the residual $Q_i$-action.
\item $Y_i\neq\emptyset$, for every $i\in\{1,\dots, a\}$,
\item  $H_i$ acts freely on $X_{i-1}\setminus Y_i$, for every $i\in\{1,\dots, a\}$,
\item  around every point of $Y_i$, there exist holomorphic coordinates in which
\[
\psi_i(z_1,\ldots,z_n)
=
(z_1,\ldots,z_{n-k_i},
 e^{2\pi\sqrt{-1}/k_i} z_{n-k_i+1},\ldots,e^{2\pi\sqrt{-1}/k_i} z_n),
\]
for every $i\in\{1,\dots, a\}$.
\end{enumerate}
\end{defi}

This definition is well posed, as we establish below.

\begin{prop}\label{prop:good-factorization}
Suppose that the action of $G$ on $X$ admits a good factorization. Then, at every step:
\begin{enumerate}
\item
The $Q_{i-1}$-action preserves $Y_i$ and lifts uniquely to $B_i$, making the blow-up map
\[
\pi_i:B_i\longrightarrow X_{i-1}
\]
$Q_{i-1}$-equivariant. Its restriction to $H_i$ is the action generated by $\tilde{\psi}_i$.

\item
The lifted action induces a holomorphic action of $Q_i$ on $X_i$.

\item
The space $X_i$ is a connected smooth compact complex manifold, and there is a $Q_i$-equivariant resolution
\[
f_i:X_i\longrightarrow X/G_i.
\]
\end{enumerate}
In particular, $f_a:X_a\longrightarrow X/G$ is a smooth compact complex resolution.
\end{prop}

\begin{proof}
We argue by induction, starting with $X_0=X$, $Q_0=G$, and $f_0=\operatorname{id}_X$. Suppose that $X_{i-1}$ is smooth and carries a
$Q_{i-1}$-action for which
\[
f_{i-1}:X_{i-1}\longrightarrow X/G_{i-1}
\]
is an equivariant resolution.\smallskip 

\noindent (1) Since $G_i\trianglelefteq G$, we have that  $H_i\trianglelefteq Q_{i-1}$, and $Q_{i-1}/H_i\cong Q_i$. Since $H_i\trianglelefteq Q_{i-1}$, the $H_i$-fixed locus $Y_i$ is also $Q_{i-1}$-invariant. By functoriality of the blow-up, each $g\in Q_{i-1}$ then has a unique lift $\tilde g\in\operatorname{Aut}(B_i)$ satisfying
\[
\pi_i\circ\tilde g=g\circ\pi_i.
\]
From uniqueness of the lift, we have a group action of $Q_{i-1}$ on $B_i$, and restricting it to $H_i$ gives the action generated by $\tilde{\psi}_i$.\smallskip

\noindent (2) Let $q_i:B_i\longrightarrow X_i$ be the quotient map. The holomorphic residual action of $Q_{i-1}/H_i\cong Q_i$ is defined by
\[
(gH_i)\cdot q_i(b):=q_i(\tilde g\,b),
\]
which is well defined by normality of $H_i$ in $Q_{i-1}$.\smallskip

\noindent (3) We verify that $X_i$ is smooth. Away from the exceptional divisor $E_i:=\pi_i^{-1}(Y_i)\subset B_i$, the $H_i$-action on $B_{i}$ is free by assumption. Near $Y_i$ on $X_{i-1}$, write the local coordinates as
\[
(z_1,\dots, z_{n-k_i},z_{n-k_i+1},\dots, z_n),
\qquad
Y_i=\{z_{n-k_i+1}=\dots =z_n=0\},
\]
so that the blow-up $B_i$ has local expression
\begin{align*}
\{((z_1,\dots, z_{n-k_i},z_{n-k_i+1},\dots, z_n),&[l_{n-k_i+1},\dots, l_n])\\
&:z_{n-k_i+j}l_{n-k_i+m}=z_{n-k_i+m}l_{n-k_i+j}, \quad j,m\in\{1,\dots, k_i\}\}.
\end{align*}
Then, without loss of generality, in the standard local chart $\{l_{n-k_i+1}\neq 0\}$,
\[
z_j=\zeta_j, \quad j\in\{1,\dots, n-k_i+1\}, \quad z_j=\zeta_{n-k_i+1}\zeta_j, \qquad j\in\{n-k_i+2,\dots,n\},
\]
the lifted generator $\tilde{\psi}_i$ acts by
\[
\tilde{\psi}_i(\zeta_1,\dots,\zeta_n)
=(\zeta_1,\dots,\zeta_{n-k_i},
e^{2\pi\sqrt{-1}/k_i}\zeta_{n-k_i+1},
\zeta_{n-k_i+2},\dots,\zeta_n).
\]

Consequently, defining $t_j:=\zeta_j$, for every $j\neq n-k_i+1$, and $t_{n-k_i+1}:=\zeta_{n-k_i+1}^{k_i}$ we obtain holomorphic coordinates on the locus $\{l_{n-k_i+1}\neq 0\}/\langle\tilde{\psi}_{i}\rangle$. 
Indeed, the power series of an invariant holomorphic function
contains only powers of $\zeta_{n-k_i+1}$ divisible by $k_i$. Thus
each quotient coordinate in a second chart is holomorphic in the
$t_j$ on the intersection.
Thus $X_i$  is a smooth, connected and compact complex manifold (see also \cite[Proposition 2.7]{KasSte}).

Observe that the $H_i$-equivariant blow-up map $\pi_i\colon B_i\rightarrow X_{i-1}$ descends to a map $\rho_i:X_i\longrightarrow X_{i-1}/H_i$ defined by
\[
\rho_i(q_i(b))=[\pi_i(b)]_{H_i}, \qquad b\in B_i.
\]
This map is proper and bimeromorphic, since it is
an isomorphism away from the image of $Y_i$, and it is $Q_i$-equivariant by construction. Likewise, equivariance of $f_{i-1}$ induces a $Q_i$-equivariant proper bimeromorphic map
\[
\hat{f}_{i-1}:X_{i-1}/H_i
\longrightarrow
(X/G_{i-1})/H_i\cong X/G_i.
\]
Here the action on $X/G_{i-1}$ is
\[
(gG_{i-1})\cdot[x]_{G_{i-1}}
=
[gx]_{G_{i-1}},
\]
which is well defined because $G_{i-1}$ is normal
in $G$.

Therefore
\[
f_i:=\hat f_{i-1}\circ\rho_i
\]
is a $Q_i$-equivariant resolution of $X/G_i$.
This completes the induction.
\end{proof}
The cohomology of the manifold resulting from the pair of a good factorization can be described explicitly in terms of the cohomology of the associated orbifolds and the contribution from the invariant part of the exceptional divisors.
\begin{prop}\label{prop:cyclic}
Let $X$ be a connected compact complex manifold of complex dimension
$n$ and 
$G\subseteq\operatorname{Aut}(X)$ be a finite group. Assume that $(X,G)$ admits a good factorization
\[
\{1\}=G_0\leq \dots \leq G_a=G,
\]
with the notations of Definition \ref{def:good-factorization}.
Then,
\[
H_{\sharp}^{p,q}(X_a)
\cong
H_{\sharp}^{p,q}(X/G)
\oplus
\bigoplus_{i=1}^{a}
\bigoplus_{j=1}^{k_i-1}
H_{\sharp}^{p-j,q-j}(Y_i)^{G/G_{i-1}}, \qquad \sharp\in\{BC,A\},
\]
and, for every $l$, an isomorphism
\[
H_{dR}^{l}(X_a;\mathbb C)
\cong
H_{dR}^{l}(X/G;\mathbb C)
\oplus
\bigoplus_{i=1}^{a}
\bigoplus_{j=1}^{k_i-1}
H_{dR}^{l-2j}(Y_i;\mathbb C)^{G/G_{i-1}}.
\]
\end{prop}

\begin{proof}
Since $X_i=B_i/H_i$ is smooth, the pullback of the quotient map $q_i\colon B_i\rightarrow X_i$ induces
an $E_1$-isomorphism from the double complex of $X_i$
to the $H_i$-invariant double complex of $B_i$
\cite[Corollary~2.10]{KasSte}. Therefore $q_i^*$ induces the isomorphisms
\cite[Lemma~4]{StelzigBlowup}.
\[
H_{\sharp}^{p,q}(X_i)
\cong H_{\sharp}^{p,q}(B_i)^{H_i},
\qquad \sharp\in\{BC,A\}, \qquad 
H_{dR}^{l}(X_i)
\cong H_{dR}^{l}(B_i)^{H_i},
\]
compatible with the residual $Q_i$-action. By Lemma \ref{lemma:blow-up}, the lifted $H_i$-action fixes the exceptional divisor $E_i=\mathbb P(N_{Y_i|X_{i-1}})$ pointwise and preserves its tautological class. More generally, the $Q_{i-1}$-action preserves the tautological line bundle on $E_i$.
For the Bott-Chern blow-up formula, see also \cite{YanYan}.
From \cite[Proposition 3.1 and Theorem 5.1]{StelzigBlowup}  and the proof of \cite[Theorem~25]{ASTT}, the equivariant blow-up and projective bundle formulas therefore give
\begin{equation}\label{eq:blow-up-Bi-sharp}
H_{\sharp}^{p,q}(B_i)
\cong
H_{\sharp}^{p,q}(X_{i-1})
\oplus
\bigoplus_{j=1}^{k_i-1}
H_{\sharp}^{p-j,q-j}(Y_i), \qquad \sharp\in\{BC,A\},
\end{equation}
and
\begin{equation}\label{eq:blow-up-Bi-dR}
H_{dR}^{l}(B_i)
\cong
H_{dR}^{l}(X_{i-1})
\oplus
\bigoplus_{j=1}^{k_i-1}
H_{dR}^{l-2j}(Y_i).
\end{equation}
as $Q_{i-1}$-representations.  For any $Q_{i-1}$-representation $V$, since $H_i\trianglelefteq Q_{i-1}$ and
$Q_{i-1}/H_i\cong Q_i$, we have
\[
(V^{H_i})^{Q_i}=V^{Q_{i-1}}.
\]
Hence, 
\[
H_{\sharp}^{p,q}(X_i)^{Q_i}
\cong (H^{p,q}_{\sharp}(B_i)^{H_i})^{Q_i}\cong H^{p,q}_{\sharp}(B_i)^{Q_{i-1}}, \qquad \sharp\in\{BC,A\},
\]
and
\[
H_{dR}^{l}(X_i)^{Q_i}
\cong (H^{l}_{dR}(B_i)^{H_i})^{Q_i}\cong H^{l}_{dR}(B_i)^{Q_{i-1}}.
\]
From \eqref{eq:blow-up-Bi-sharp} and \eqref{eq:blow-up-Bi-dR}, then 
\[
H_{\sharp}^{p,q}(X_i)^{Q_i}\cong H_{\sharp}^{p,q}(X_{i-1})^{Q_{i-1}}
\oplus
\bigoplus_{j=1}^{k_i-1}
H_{\sharp}^{p-j,q-j}(Y_i)^{Q_{i-1}}, \qquad \sharp\in\{BC,A\},
\]
and
\[
H_{dR}^{l}(X_i)^{Q_i}
\cong
H_{dR}^{l}(X_{i-1})^{Q_{i-1}}
\oplus
\bigoplus_{j=1}^{k_i-1}
H_{dR}^{l-2j}(Y_i)^{Q_{i-1}}.
\]
Iterating these identities, using $Q_a=\{1\}$ and $Q_0=G$,
proves the asserted formulas, since
\[
H_{\sharp}^{p,q}(X)^G\cong H_{\sharp}^{p,q}(X/G),
\qquad
H_{dR}^{l}(X)^G\cong H_{dR}^{l}(X/G).
\]
\end{proof}
We prove this preliminary lemma.

\begin{lemma}\label{lem:calabi-yau-res}
Let $X$ be a connected compact complex manifold of complex
dimension $n$ with holomorphically trivial canonical bundle.
Let $\psi\in\operatorname{Aut}(X)$ have finite order $k\geq 2$,
and assume that $Y:=Fix_{\psi}\neq\varnothing$
and that $\langle\psi\rangle$ acts freely on $X\setminus Y$.
Suppose that, around every point of $Y$, $\psi$ has local expression
\[
\psi(z_1,\ldots,z_n)
=
(z_1,\ldots,z_{n-k},
 e^{2\pi\sqrt{-1}/k}z_{n-k+1},\ldots,
 e^{2\pi\sqrt{-1}/k}z_n),
\]
with $\dim_\C Y=n-k=:r$. Then, the manifold $Bl_{Y}X/\langle\tilde{\psi}\rangle$ has holomorphically  trivial canonical bundle.
\begin{proof}
Firstly, we observe that $Bl_YX/\langle\tilde{\psi}\rangle$ is a smooth compact complex manifold by Proposition \ref{prop:good-factorization}.

Now, let $\Omega$ be a holomorphic global nowhere vanishing section of $K_X$. Locally, $\Omega$ is written as $\Omega=f\,dz_1\wedge \dots\wedge dz_n$, with $f=f(z_1,\dots, z_n)$ a local holomorphic nowhere vanishing function. We note that $\Omega$ is $\psi$-invariant. Indeed, $\psi^*\Omega=\lambda \Omega$, for some $\lambda \in\C\setminus\{0\}$, since $\psi^*\Omega/\Omega$ is a holomorphic function on the connected compact manifold $X$. Let now $p\in Y$, i.e., $\psi(p)=p$. Then,
\[
\begin{aligned}
(\psi^*\Omega)_p
 &= f(\psi(p))\bigl(e^{2\pi i/k}\bigr)^k
    (dz_1\wedge\cdots\wedge dz_n)|_p\\
 &= f(p)(dz_1\wedge\cdots\wedge dz_n)|_p.
\end{aligned}
\]

On the other hand, $(\psi^*\Omega)_p=\lambda \Omega_p=\lambda f(p)(dz_1\wedge \dots\wedge dz_n)$. Since $f(p)\neq 0$, then $\lambda=1$ and $\psi^*\Omega=\Omega$ on $X$.
Moreover, from $\psi^*\Omega=\Omega$ and $\psi^*(dz_1\wedge \dots \wedge dz_n)=dz_1\wedge \dots \wedge dz_n$, we have that
\[
fdz_1\wedge \dots\wedge dz_n=\psi^* f dz_1\wedge \dots\wedge dz_n,
\]
i.e., $f$ is a local $\psi$-invariant holomorphic nowhere vanishing  function.

We observe that $Y=\dot\cup_i D_i$ is a compact complex submanifold of $X$, given by the disjoint union of fixed loci by the action of $\psi$.  By assumption, for every point $p\in D_i$, there exist a neighborhood $U$ and local coordinates $(z_1,\dots, z_n)$ such that 
$$
\psi(z_1,\dots, z_n)=(z_1, \dots, z_{r}, e^{2\pi i/k}z_{r+1},\dots, e^{2\pi i/k} z_n ),
$$
so that  $V:=D_i\cap U=\{z_{r+1}=\dots =z_{n}=0\}$.

Let us now blow up $X$ along $D_i$. The local model $\tilde{\Delta}:=Bl_VU$ of $\pi\colon Bl_{D_i}X\rightarrow X$ is then given by
\[
\tilde{\Delta}:=\{((z_1,\dots, z_r,z_{r+1},\dots, z_n),[l_{r+1}:\dots :l_n]):z_{r+i}l_{r+j}=z_{r+j}l_{r+i}, \ 1\leq i,j\leq k\}\subset U\times \mathbb{CP}^{k-1}.
\]
Without loss of generality, we can consider a standard chart on $\tilde{\Delta}$, e.g., $\tilde{U}:=\{l_{r+1}\neq 0\}$, with coordinates given by
\[
\zeta_j=z_j, \quad 1\leq j\leq r+1, \quad \zeta_j=\frac{l_j}{l_{r+1}}, \quad r+2\leq j \leq n. 
\]
The projection map $\pi$ reads $\pi(\zeta_1,\dots, \zeta_n)=(\zeta_1,\dots,  \zeta_{r+1},\zeta_{r+1}\zeta_{r+2},\dots, \zeta_{r+1}\zeta_n)$.

We take the pullback of $\Omega$ on $Bl_YX$. Locally on $\tilde{U}$, we obtain
\[
\pi^*\Omega=\pi^*f\cdot \zeta_{r+1}^{k-1} d\zeta_1\wedge \dots \wedge d\zeta_n.
\]
The induced action of $\tilde{\psi}$ on $\tilde{U}$ is written as
\[
\tilde{\psi}(\zeta_1,\dots, \zeta_n)=(\zeta_1,\dots, e^{2\pi i/k}\zeta_{r+1},\dots, \zeta_n),
\]
so we can give smooth holomorphic charts on $ \tilde{U}/\langle\tilde{\psi}\rangle$, as in Proposition \ref{prop:good-factorization}, via
\begin{equation}\label{eq:coord-quotient}
t_{r+1}:=\zeta_{r+1}^k, \qquad t_j:=\zeta_j,\quad 1\leq j\leq n,\quad j\neq r+1.
\end{equation}

Both $\Omega$ and $f$ are $\psi$-invariant, so their pullbacks are
$\tilde\psi$-invariant by (2) of Lemma \ref{lemma:blow-up}. We show that both tensors descend to smooth tensors on the quotient.

For the function $\pi^*f$, write its convergent expansion in the radial coordinate:
\[
\pi^*f=\sum_{m\geq0}a_m(\zeta_1,\ldots,
\widehat{\zeta_{r+1}},\ldots,\zeta_n)\zeta_{r+1}^m.
\]
Invariance gives $(e^{2\pi im/k}-1)a_m=0$. Thus only powers $m=k\ell$
occur, and
\[
F(t_1,\ldots,t_n):=\sum_{\ell\geq0}
a_{k\ell}(t_1,\ldots,\widehat{t_{r+1}},\ldots,t_n)t_{r+1}^{\ell}
\]
is smooth, holomorphic, and, since it satisfies $q^*F=\pi^*f$, nowhere vanishing.

For $\pi^*\Omega$, we define the form $\hat{\Omega}$ on $ \tilde{U}/\langle\tilde{\psi}\rangle$ by
\[
\hat{\Omega}:=\frac{1}{k}F(t_1,\dots, t_n)dt_1\wedge \dots \wedge dt_n.
\]
We note that $\hat{\Omega}$ is a local smooth holomorphic form on $\tilde{U}/\langle\tilde{\psi}\rangle$ whose pullback on $\tilde{U}$ is precisely
\[
q^*\hat{\Omega}=\frac{1}{k}q^*F d\zeta_1\wedge \dots \wedge k\zeta_{r+1}^{k-1}d\zeta_{r+1}\wedge \dots\wedge d\zeta_n=\pi^*\Omega.
\]
Away from the exceptional divisor, $\pi^*\Omega$ descends because
the action is free. The local forms constructed above agree on
overlaps: their pullbacks are all equal to $\pi^*\Omega$, so they
agree off the branch locus and hence everywhere by continuity.
They therefore define a nowhere vanishing holomorphic $n$-form
on $\operatorname{Bl}_Y X/\langle\tilde\psi\rangle$.
\end{proof}
\end{lemma}

By Egidi's criterion \cite[Theorem~3.3]{E}, a nonzero positive
$i\del\dbar$-exact current of bidegree $(n-1,n-1)$ obstructs the
existence of SKT metrics. For an obstruction in terms of smooth
forms, see also \cite[Lemma~3.5]{STpluri}. In the next lemma, we give a general obstruction to SKT metrics on
resolutions of finite quotients.

\begin{lemma}\label{lem:no-skt-resolution}
Let $X$ be a connected compact complex manifold of dimension $n\geq2$,
and suppose that it admits a nonzero strongly positive form
\[
T=i\del\dbar\beta\in\cala^{n-1,n-1}(X),
\qquad \beta\in\cala^{n-2,n-2}(X)\text{ real and smooth}.
\]
If $F$ is a finite group of holomorphic automorphisms of $X$, no smooth
compact complex resolution $M\to X/F$ admits an SKT metric.
In particular, every such resolution is non-K\"ahler.
\end{lemma}
\begin{proof}
Let $f\colon X\to X/F$ be the quotient map and let
$r\colon M\to X/F$ be a smooth compact complex resolution.
Choose a dense open subset $U\subset X/F$ over which $r$ is an
isomorphism, with analytic complement. Over $f^{-1}(U)$ the fibre
product
\[
 X\times_{X/F}M=\{(x,y)\in X\times M:f(x)=r(y)\}
\]
is the graph of $r^{-1}\circ f$. Since $f^{-1}(U)$ is a connected
open subset of $X$, this graph is irreducible. Thus the fibre
product has a unique irreducible component dominating $X$.
We denote it, with its reduced structure, by $\mathcal Z$.

Applying resolution of singularities to $\mathcal Z$
\cite[Theorem 2.0.1]{Wlo09} (see also \cite{AHV18}), we obtain a smooth compact complex
manifold $W$, a proper bimeromorphic map $W\to\mathcal Z$,
and, by composing with the two projections, a commutative diagram
\[
\begin{tikzcd}
X \arrow[d,"f"'] & W \arrow[d,"q"] \arrow[l,"p"']\\ X/F
 & M \arrow[l,"r"] ,
\end{tikzcd}
\]
where $p$ is a modification and $q$ is holomorphic.
Over the dense open subset $U\subset X/F$ where $r$ is
an isomorphism, commutativity and the surjectivity of
$p$ and $f$ give
\[
q\bigl(p^{-1}(f^{-1}(U))\bigr)=r^{-1}(U).
\]
Hence $q$ is dominant.
As $\dim_\C W=\dim_\C M=n$, it is generically finite;
moreover, it is surjective because $W$ is compact.
Consequently,
\[
W_0:=\{w\in W:\operatorname{rank}_{\C}(dp_w)
=\operatorname{rank}_{\C}(dq_w)=n\}
\]
is a dense open subset of $W$.

Suppose that $\omega$ is the fundamental form of an SKT metric
on $M$, so that $\omega>0$ and $\del\dbar\omega=0$. Put
\[
\eta:=q^*\omega,\qquad \gamma:=p^*\beta.
\]
Since $p$ and $q$ are holomorphic,
\[
p^*T=i\del\dbar\gamma,\qquad
\del\dbar\eta=q^*(\del\dbar\omega)=0.
\]
Furthermore, since $p^*T$ is strongly positive and $\eta$ is
semipositive, on $W$ it holds that
\[
p^*T\wedge\eta\geq0.
\]
%We now claim that the form $p^*T\wedge \eta$ has strictly positive integral on $W$.
Let us set
$$V:=\{x\in X:T_x\neq0\}.$$ We observe that $V$ is open and nonempty, since $T$ is smooth and does not vanish
identically. As $p$ is surjective, $p^{-1}(V)$ is a nonempty open
subset of $W$, and it has non-trivial intersection with the dense open set $W_0$. On the
intersection $p^{-1}(V)\cap W_0$, the $(n-1,n-1)$-form $p^*T$ is
strongly positive and nowhere zero, while $\eta=q^*\omega$ is positive
definite. Consequently, $p^*T\wedge\eta$ restricts to a strictly
positive volume form on the intersection. Moreover, since it is nonnegative on all of $W$, we
conclude that
\[
\int_W p^*T\wedge\eta>0.
\]
However, $W$ is compact without boundary and all the forms introduced
are smooth. Hence, using Stokes' theorem together
with $\del\dbar\eta=0$, we obtain
\[
0<\int_Wp^*T\wedge\eta
=i\int_W\del\dbar\gamma\wedge\eta
=i\int_W\gamma\wedge\del\dbar\eta=0,
\]
which is a contradiction. Therefore, $M$ does not admit any SKT metric and, a
fortiori, it is not K\"ahler.
\end{proof}

\begin{lemma}\label{lem:balanced-quotient}
Let $B$ be a connected compact complex manifold of dimension $n\geq2$,
let $H\subseteq\operatorname{Aut}(B)$ be finite and assume that
$M:=B/H$ is smooth. If $B$ is balanced, also $M$ is balanced.

Conversely, if $M$ is balanced, also $B$ is balanced.
This implication holds more in general for any finite surjective holomorphic map
$q\colon B\to M$ between connected compact complex manifolds.
\end{lemma}

\begin{proof}
Let $q\colon B\to M$ denote the quotient map.
Let $\omega$ be a balanced Hermitian form on $B$. Then
\[
\Omega:=\frac1{|H|}\sum_{h\in H}h^*(\omega^{n-1})
\]
is smooth, strictly positive, $d$-closed and $H$-invariant on $B$.
We descend its Bott-Chern class, since the form itself need not
descend smoothly across the branch locus. Indeed, as in the proof of
Proposition~\ref{prop:cyclic} (see \cite[Corollary~2.10]{KasSte}
and \cite[Lemma~4]{StelzigBlowup}),
\[
q^*\colon H_{BC}^{n-1,n-1}(M)
\xrightarrow{\ \simeq\ } H_{BC}^{n-1,n-1}(B)^H.
\]
Thus $\Omega=q^*\eta+i\del\dbar\beta$ for smooth real forms $\eta$ on
$M$ and $\beta$ on $B$, with $d\eta=0$.

Let $T$ be a nonzero positive $\del\dbar$-closed $(1,1)$-current on $M$.
Since $q$ is finite, $q^*T$ is well defined, positive and
$\del\dbar$-closed by \cite[Theorem~1.1]{DSbalanced}.
Moreover, $q_*q^*T=|H|T$. Indeed, on a relatively compact ball in a
coordinate chart, convolution gives smooth positive $\del\dbar$-closed
forms $T_\nu$ converging weakly to $T$. 

Let $\chi$ be any test form with support in the ball. By the degree
formula,
\[
\langle q^*T_\nu,q^*\chi\rangle=|H|\langle T_\nu,\chi\rangle,
\]
and the corresponding identity for $T$ follows from the weak continuity
of pullback, which is part of the same theorem. In particular, $q^*T$
is nonzero, so that
\[
0<\langle q^*T,\Omega\rangle
=\langle q^*T,q^*\eta\rangle=|H|\langle T,\eta\rangle .
\]
We may now apply \cite[Lemma~3.3]{FXbalanced}, which provides a smooth
strictly positive representative $\eta+i\del\dbar\gamma$ of the class
of $\eta$. Taking its $(n-1)$-st root yields a balanced Hermitian form
on $M$.

Conversely, let $q\colon B\to M$ be a finite surjective holomorphic
map and let $\omega$ be a balanced Hermitian form on $M$. Then
$\Omega:=q^*(\omega^{n-1})$ is $d$-closed and semipositive.
If $q$ is unramified, $q^*\omega$ is balanced. Otherwise, $\Omega$
is strictly positive outside the ramification divisor $R$.
For each irreducible component $R_j$ of $R$, the image $q(R_j)$
has dimension $n-1$, since $q$ is finite. Thus
\[
 \int_{R_j}\Omega
 =\deg\bigl(q|_{R_j}\colon R_j\to q(R_j)\bigr)
   \int_{q(R_j)}\omega^{n-1}>0.
\]
By \cite[Proposition~3.8]{FXbalanced}, the Bott-Chern class of
$\Omega$ contains a smooth strictly positive representative.
Its positive $(n-1)$-st root is a balanced Hermitian form on $B$.
\end{proof}
We finally prove that the good factorization of a finite group of biholomorphism acting on a connected compact complex manifold can give rise, under suitable assumptions, to  compact complex manifolds with relevant geometrical properties.
\begin{thm}\label{thm:stability-theorem}
Let $X$ be a connected compact complex manifold of dimension $n\geq2$
and $G\subseteq\operatorname{Aut}(X)$ a finite group. Assume that
$(X,G)$ admits a good factorization as in
Definition~\ref{def:good-factorization}. Then:
\begin{enumerate}
\item If $K_X$ is holomorphically trivial, so is $K_{X_a}$.
\item If $X/G$ and every center $Y_i$ satisfy the $\del\dbar$-Lemma,
then so does $X_a$.
\item If, for some $0\leq j<a$, there exists a real form
$\beta_j\in\mathcal A^{n-2,n-2}(X_j)$ such that
$T_j:=i\del\dbar\beta_j$ is strongly positive and nonzero,
then $X_a$ admits no SKT metric. In particular, $X_a$ is not K\"ahler.
\item $X_a$ admits a balanced metric if and only if $X$ does.
\end{enumerate}
\end{thm}

\begin{proof}
(1) By Proposition \ref{prop:good-factorization},
each $X_i$ is a connected smooth compact complex
manifold. The local action and freeness conditions
in Definition \ref{def:good-factorization} allow
us to apply Lemma \ref{lem:calabi-yau-res}
at every step. Induction therefore proves that
$K_{X_i}$ is holomorphically trivial for every $i$.

\smallskip
\noindent
(2) If a compact complex manifold $M$ satisfies
the $\partial\bar\partial$-Lemma, the natural
isomorphisms
\[
\bigoplus_{p+q=m}H_{BC}^{p,q}(M)
\xrightarrow{\;\simeq\;}H_{dR}^{m}(M;\mathbb C),
\qquad
H_{BC}^{p,q}(M)
\xrightarrow{\;\simeq\;}H_A^{p,q}(M)
\]
are equivariant under biholomorphisms.
Consequently, for every finite group $L$ acting
holomorphically on $M$,
\[
\sum_{p+q=m}\dim_{\mathbb C}H_{BC}^{p,q}(M)^L
=
\sum_{p+q=m}\dim_{\mathbb C}H_A^{p,q}(M)^L
=
\dim_{\mathbb C}H_{dR}^{m}(M;\mathbb C)^L,
\]
because the displayed natural isomorphisms restrict to isomorphisms on invariant subspaces. 
We apply these identities to $M=Y_i$ and $L=Q_{i-1}$.
Note that the analogous identities hold for the orbifold
$X/G$ by assumption. The decompositions in
Proposition \ref{prop:cyclic} therefore imply
\[
\sum_{p+q=l}h_{BC}^{p,q}(X_a)
=
\sum_{p+q=l}h_A^{p,q}(X_a)
=
b_l(X_a)
\]
for every $l$.
The $\del\dbar$-lemma numerical characterization
\cite[Theorem~B]{AT-0} now implies that $X_a$
satisfies the $\partial\bar\partial$-Lemma.
\smallskip

\noindent (3) If $X_j$ admits a nonzero strongly positive $\del\dbar$-exact $(n-1,n-1)$-form $T_j$, then we apply Lemma \ref{lem:no-skt-resolution} to the smooth resolution  $X_a\rightarrow X_j/(G/G_j)$ given by the
good  factorization
\[
\{1\}=\frac{G_j}{G_j}\subset \frac{G_{j+1}}{G_j}\subset \dots \subset\frac{G_a}{G_{j}}=\frac{G}{G_{j}}
\]
of the finite action of $G/G_{j}$ on $X_j$. As a result, $X_a$ admits no SKT metric and, hence, no K\"ahler metric. 

\par\noindent
(4) At each step $X_{i-1}\xleftarrow{\pi_i}B_i\xrightarrow{q_i}X_i$,
$\pi_i$ is a modification and $q_i$ is the quotient by the finite
group $H_i$. Hence
\[
X_{i-1}\ \text{is balanced}
\ \Longleftrightarrow\ B_i\ \text{is balanced}
\ \Longleftrightarrow\ X_i\ \text{is balanced}
\]
by \cite[Corollary~5.7]{AB96} and Lemma~\ref{lem:balanced-quotient},
respectively. The assertion follows by induction.

\end{proof}
\begin{rmk}
We observe that, under the same hypothesis of (3), none of the compact complex manifolds $\{X_l\}_{j\leq l\leq a}$ admits an SKT metric. For $l=j$, it follows from Lemma~\ref{lem:no-skt-resolution}
with the trivial group. For $l>j$ we apply Lemma \ref{lem:no-skt-resolution} to the smooth resolution $X_l\rightarrow X_j/(G_l/G_j)$ given by the good factorization
\[
1= \frac{G_{j}}{G_j}\subset\frac{G_{j+1}}{G_j}\subset\dots \subset \frac{G_l}{G_j}
\]
of the finite action of ${G_l}/{G_j}$ on $X_j$.

By (4) and the bimeromorphic invariance of balancedness
\cite{AB96}, we also have
\[
 X/G\in\mathcal B\quad\Longleftrightarrow\quad
 X\ \text{admits a balanced metric},
\]
where $\mathcal B$ is the class of reduced compact complex spaces
admitting a balanced resolution \cite[Definition~2.1]{FMX}.
Fu and Xia \cite{FuXiaRes} proved that every resolution of a
compact reduced balanced complex space of pure dimension at least
two is balanced. Here we assume balancedness on $X$ and need no
balanced form on the underlying complex space $X/G$.
\end{rmk}

The existence of balanced metrics on compact complex parallelisable
manifolds is classical \cite{AG86}. For the non-existence of SKT
metrics when the manifold is not a torus, see
\cite[Proposition~4.1]{AGL23} and \cite[Theorem~5.1]{LGT25}. As a direct application of Theorem \ref{thm:stability-theorem}, we obtain the following.
\begin{cor}\label{cor:parallelisable-balanced}
Under the assumptions of Theorem~\ref{thm:stability-theorem}, suppose
that $X$ is complex parallelisable and is not a complex torus.
Then $K_{X_a}$ is holomorphically trivial and every smooth compact
resolution of $X/G$ admits a balanced metric but no SKT metric.
\end{cor}

\begin{proof}
Let $\phi^1,\ldots,\phi^n$ be a global holomorphic coframe.
Its top exterior product trivializes $K_X$. Every holomorphic
$(n-1)$-form $\theta$ is closed, since Stokes' theorem gives
\[
\int_X i^{n^2}d\theta\wedge\overline{d\theta}
=\int_X d\big(i^{n^2}\theta\wedge\overline{d\theta}\big)=0.
\]
Thus $\omega=\frac i2\sum_j\phi^j\wedge\bar\phi^j$ is balanced:
$\omega^{n-1}$ is a linear combination of products of such forms
and their conjugates.

Some $\xi=\phi^j$ satisfies $d\xi\neq0$, since otherwise the dual
frame would commute and $X$ would be a torus by \cite{Wang}.
Choose a coframe monomial $\alpha$ of degree $r=n-2$ such that
$\alpha\wedge d\xi\not\equiv0$. Since $d(\alpha\wedge\xi)=0$,
we have $d\alpha\not\equiv0$. Hence
\[
i\del\dbar\big(i^{r^2}\alpha\wedge\bar\alpha\big)
=i^{(r+1)^2}d\alpha\wedge\overline{d\alpha}
\]
is nonzero and strongly positive, as every $(n-1,0)$-form is pointwise
decomposable. Lemma~\ref{lem:no-skt-resolution} excludes SKT metrics
on every such resolution. Theorem~\ref{thm:stability-theorem}(1),(4)
gives the assertions on $X_a$, and balancedness passes to any other
resolution by bimeromorphic invariance \cite{AB96}.
\end{proof}

\section{Non-K\"ahler Calabi-Yau \texorpdfstring{$\del\dbar$}{ddbar}-resolutions of complex parallelisable orbifolds}

We now present some applications of the techniques introduced in Section \ref{sec:techniques} to construct new compact balanced non-K\"ahler Calabi-Yau manifolds satisfying the $\del\dbar$-Lemma.

We first revisit the resolution of the Iwasawa quotient constructed
in \cite[proof of Theorem~7.1]{ST22}. We then treat complex
parallelisable Nakamura manifolds and complex Heisenberg bundles over
elliptic curves. 
In each case we verify the good factorization and the $\del\dbar$-Lemma
for the orbifold and the blow-up centers. Theorem~\ref{thm:stability-theorem}
and Corollary~\ref{cor:parallelisable-balanced} then give the desired
resolutions, which admit balanced metrics but no SKT metrics.

\subsection{Iwasawa manifold \texorpdfstring{$\mathbb{I}_{3}$}{I3}}
Let $X:=\mathbb{I}_3=\Gamma\backslash G$, where $G=\mathbb{H}(3;\C)\cong (\C^3,\ast)$ and $\Gamma=G\cap GL(3;\Z[i])$. The multiplication $\ast$ is defined as
\[
y\ast z:=(z_1+y_1,z_2+y_2,z_3+y_3+y_1z_2), \qquad y,z\in\C^3.
\]
Set
\[
\phi^1:=dz_1,\quad \phi^2:=dz_2,\quad \phi^3:=dz_3-z_1dz_2,
\]
so that
\[
d\phi^1=0, \quad d\phi^{2}=0, \quad d\phi^3=-\phi^{12}.
\]
For every $y\in G$, $(L_y)^*\phi^i=\phi^i$, $i\in\{1,2,3\}$, so that $\{\phi^1, \phi^2,\phi^3\}$ descend to a global coframe of holomorphic invariant $1$-forms on $X$.  Define the biholomorphic homomorphism $\sigma\colon (\C^3,\ast)\rightarrow (\C^3,\ast) $ by 
\[
\sigma(z_1,z_2,z_3):=(iz_1,iz_2,-z_3).
\]
Then $|\sigma|=4$ and $\sigma(\Gamma)\subset \Gamma$, i.e., $\sigma$ descends to a (non-free) action on $X$.
Let us denote by $\hat{X}=X/\langle\sigma\rangle$ the obtained global-quotient type orbifold. Note that
\[
\sigma^*\phi^1=i\phi^1,\quad \sigma^*\phi^2=i\phi^2, \quad \sigma^*\phi^3=-\phi^3.
\]
From the identification $H_{BC}^{p,q}(\hat{X})=\left(H_{BC}^{p,q}(X)\right)^{\sigma}$ and $\mathcal{A}^{p,q}(\hat{X})=\left(\mathcal{A}^{p,q}(X)\right)^{\sigma}$, we obtain immediately that $H_{BC}^{0,0}(\hat{X})\cong H_{BC}^{3,3}(\hat{X})\cong \C$ and, up to complex conjugation,
\begin{align*}
H_{BC}^{1,1}(\hat{X})&\cong \C\langle [\phi^{1\overline{1}}],[\phi^{1\overline{2}}],[\phi^{2\overline{1}}],[\phi^{2\overline{2}}]\rangle,\\
H_{BC}^{3,0}(\hat{X})&\cong \C\langle[\phi^{123}]\rangle,\\
H_{BC}^{2,2}(\hat{X})&\cong \C\langle[\phi^{23\overline{23}}],[\phi^{23\overline{13}}],[\phi^{13\overline{13}}],[\phi^{13\overline{23}}]\rangle,
\end{align*}
see, e.g., \cite{Ang}. 
In particular, $\hat{X}$ satisfies the $\del\dbar$-Lemma \cite{ST22}. We have the following result. \begin{thm}\label{thm:5.1}
There exists a resolution $\tilde{X}$ of the complex orbifold $\hat{X}=X/ \langle \sigma\rangle$ which is a $3$-dimensional compact complex manifold such that 
\begin{itemize}
    \item[i)]$\tilde{X}$ satisfies the $\del\dbar$-Lemma;
    \item[ii)] $\tilde{X}$ is a non-K\"ahler Calabi-Yau manifold;
    \item[iii)] $\tilde X$ admits a balanced metric but no SKT metric.
    \end{itemize}
\begin{proof}
Following \cite[Theorem 7.1]{ST22}, we first describe the resolution
and its blow-up centers. We will then apply Theorem \ref{thm:stability-theorem} to prove (i)--(iii).
The resolution is built via the diagram
\[
\begin{tikzcd}
    X \ar[d] & Bl_{Fix_{\psi}}X \ar[l,"\pi"'] \ar[d, "q_1"] & \\
    X/\langle\psi\rangle \ar[d] & Bl_{Fix_{\psi}}X/\langle\tilde{\psi}\rangle=:X' \ar[l] \ar[d] & Bl_{Fix_{\sigma'}}X' \ar[l,"\epsilon"'] \ar[d,"q_2"] \\
    X/\langle\sigma\rangle=:\hat{X} & X'/\langle\sigma'\rangle \ar[l] & \ar[l] Bl_{Fix_{\sigma'}}X'/\langle\tilde{\sigma'}\rangle=: \tilde{X},
\end{tikzcd}
\]
where $\psi:=\sigma^2$ and $\sigma'$ is the action induced by $\sigma$ on $X'$.

We describe the fixed loci of $\psi$ and $\sigma'$, respectively, on $X$ and $X'$, used in this diagram. For $\gamma=(a,b,c)\in\Gamma$ and $z\in \C^3$,
\[
\gamma\ast\psi(z)=z
\quad\Longleftrightarrow\quad
2z_1=a,\quad 2z_2=b,\quad c=az_2=\frac{ab}{2}.
\]
Thus the  disjoint components $D_{a,b}=\{[a/2,b/2,z_3]:z_3\in\C\}$  of $Y:=Fix_\psi\subset X$ are complex one-dimensional tori 
indexed by
\[
(a,b)\in(\Z[i]/2\Z[i])^2,\qquad ab=0\pmod2.
\]
We pick $\varepsilon:=1+i\in\Z[i]$. Then, the tori $D_{a,b}$ are indexed by the pairs 
$$
(a,b)\in\{(0,0),(0,1),(0,i),(0,\varepsilon),(1,0),(i,0),(\varepsilon,0),(\varepsilon,\varepsilon)\}
$$
and 
$$Y\cong \bigsqcup_{i=1}^8 \mathbb{T}_{\C}^1.$$
The action of $\sigma$ sends $(a,b)$ to $(ia,ib)$, so that 
$
D_{0,0}$, $D_{0,\varepsilon}$, $D_{\varepsilon,0}$, and $ D_{\varepsilon,\varepsilon}$
are preserved by $\sigma$, whereas 
the remaining four tori are exchanged in pairs, i.e., $\sigma(D_{1,0})=D_{i,0}$ and $\sigma(D_{0,1})=D_{0,i}$.

On each preserved curve $D_{a,b}$, a point is described by $[z]=[z_1,z_2,z_3]$ with $z_1=a/2$ and $z_2=b/2$. Then, if  $\gamma=((1-i)a/2,(1-i)b/2,\gamma_3)\in \Gamma$,  we have that 
% December 4 review: correction 2e
\[
\gamma\ast \sigma(z)
=(z_1,z_2,-z_3+\gamma_3+\frac{1+i}{4}ab).
\]

Therefore, the fixed points of $\sigma$ on $D_{a,b}$ satisfy
\[
2z_3=\frac{1+i}{4}ab\pmod{\Z[i]}.
\]
For $(a,b)\in\{(0,0),(0,\varepsilon),(\varepsilon,0)\}$, we have four solutions $z_3=0,\frac{1}{2},\frac i2,\frac{1+i}{2}$, whereas for $(a,b)=(\varepsilon,\varepsilon)$, we have the four solutions $z_3=\frac{1+i}{4},\frac{3+i}{4},\frac{1+3i}{4},\frac{3+3i}{4}$. Thus $Fix_\sigma$
consists of sixteen points, four for each preserved $D_{a,b}$.

For any $[z_0]\in Y$, take local coordinates $w$ given by
$[z]=[z_0\ast w]$. Since $\psi$ is a group automorphism and
$[\psi(z_0)]=[z_0]$, we have
\[
\psi([z])=[\psi(z_0)\ast\psi(w)]=[z_0\ast\psi(w)].
\]
Thus $\psi(w)=(-w_1,-w_2,w_3)$ near every point of $Y$.
At a point fixed by $\sigma$, the same argument gives
$\sigma(w)=(iw_1,iw_2,-w_3)$. We write $z_j$ for these local
coordinates in the following computation.

Now, after blowing up $X$ along $Fix_{\psi}$, we have local coordinates $\zeta_1=z_1$, $\zeta_2=\frac{l_2}{l_1}$, and $\zeta_3=z_3$ on $\{l_1\neq 0\}$, so that
\[
\tilde\psi(\zeta_1,\zeta_2,\zeta_3)=(-\zeta_1,\zeta_2,\zeta_3), \qquad \tilde\sigma(\zeta_1,\zeta_2,\zeta_3)=(i\zeta_1,\zeta_2,-\zeta_3)
\]
Consequently,
in local coordinates $t_1=\zeta_1^2$, $t_2=\zeta_2$, $t_3=\zeta_3$
on $Bl_{Fix_{\psi}}X/\langle\tilde\psi\rangle$, the induced involution is
\[
\sigma'(t_1,t_2,t_3)=(-t_1,t_2,-t_3).
\]
Its fixed locus is $\{t_1=t_3=0\}$, which corresponds to $\{((0,0,0),[1:t_2])\}$. The other blow-up chart on $\{l_2\neq 0\}$ gives the same local actions after permuting
coordinates, so that to each fixed point $[z_0]$ of $\sigma$ on $X$ corresponds one exceptional projective line fixed by $\sigma'$ on $X'$. There are no fixed points outside the exceptional divisor. Indeed, 
away from $E$, we have  $\sigma'[x]=[x]$ implies $\sigma x=x$ or $\sigma x=\psi x$, and
either equation implies $\psi x=x$. On the exceptional divisor the action
of $\tilde\psi$ is the identity, so a fixed point of $\sigma'$ must lie
over $Fix_\sigma$. Consequently
\[
Y':=Fix_{\sigma'}=\coprod_{j=1}^{16}\mathbb{CP}^1.
\]

Thus $Y$ and $Y'$ have complex codimension two, and
$\psi$ and $\sigma'$ act by $-I$ on their respective normal directions.
Both involutions act freely outside their fixed loci. Therefore
\[
\{1\}\trianglelefteq\langle\psi\rangle
\trianglelefteq\langle\sigma\rangle
\]
is a good factorization in the sense of Definition~\ref{def:good-factorization}.
Proposition~\ref{prop:good-factorization} gives the smooth compact
resolution $\tilde X\to\hat X$ displayed above.

\smallskip
\noindent (i) The orbifold $\hat X$ satisfies the $\del\dbar$-Lemma
by the cohomological calculation above. Moreover,
\[
Y\cong\coprod_{j=1}^{8}\mathbb T^1_\C,
\qquad
Y'\cong\coprod_{j=1}^{16}\mathbb{CP}^1
\]
are disjoint unions of compact K\"ahler manifolds, so both centers
satisfy the $\del\dbar$-Lemma. Theorem~\ref{thm:stability-theorem}(2)
therefore implies that $\tilde X$ satisfies the $\del\dbar$-Lemma.

\smallskip
\noindent (ii) The form $\Omega=\phi^{123}$ is a global nowhere
vanishing holomorphic $(3,0)$-form on $X$. Hence $K_X$ is
holomorphically trivial, and Theorem~\ref{thm:stability-theorem}(1)
implies that $K_{\tilde X}$ is holomorphically trivial.

To prove non-K\"ahlerness, we apply Theorem \ref{thm:stability-theorem}
directly to $X$. Set
\[
\alpha:=\phi^{3\overline3},\qquad
\beta:=\frac{i}{2}\alpha\in\cala^{1,1}(X).
\]
The form $\beta$ is real and smooth. The structure equation
$d\phi^3=-\phi^{12}$ gives
\[
\dbar\alpha=\phi^3\wedge\overline{\phi^{12}},\qquad
\del\dbar\alpha=-\phi^{12\overline{12}}.
\]
Consequently,
\[
T:=i\del\dbar\beta
=\frac12\phi^{12\overline{12}}
=\frac12(i\phi^{1\overline1})\wedge(i\phi^{2\overline2})
\]
is a nonzero strongly positive $(2,2)$-form on $X$.
Theorem \ref{thm:stability-theorem}(3), with $j=0$,
shows that $\tilde X$ admits no SKT metric and hence no K\"ahler
metric. Together with the triviality of $K_{\tilde X}$, this proves (ii).

\smallskip\noindent
(iii) The existence of a balanced metric follows from
Corollary~\ref{cor:parallelisable-balanced}. The SKT obstruction
was established in (ii).

\end{proof}
\end{thm}
\begin{rmk}
The action of $\sigma$ is also considered in \cite[Example~2.6]{GS}.
The sixteen points just found are the fixed points of the generator.
They lie on the eight elliptic curves fixed by $\sigma^2$.
At a general point of each curve the stabilizer is
$\langle\sigma^2\rangle$, and the quotient is locally
$\C\times(\C^2/\{\pm1\})$. In particular, the singularities of
$X/\langle\sigma\rangle$ are not isolated. Thus the results of
\cite[Theorem~1.1]{GS} and \cite[Theorem~2]{FusiGiusti} on the
existence of balanced Chern-Ricci flat metrics for resolutions
of isolated singularities do not apply here.
\end{rmk}

\subsection{Complex parallelisable Nakamura manifolds}\label{subsec:nakamura}  Let $G=\C\ltimes_{\rho} \C^2$, where $\rho(z_1)=\begin{pmatrix}
    e^{-z_1} & 0\\
    0 & e^{z_1}
\end{pmatrix}\in \text{Aut}(\C^2)$ and
\[
y\ast z:=(z_1+y_1,e^{-y_1}z_2+y_2,e^{y_1}z_3+y_3), \qquad y,z\in\C^3
\]
Set
\[
\phi^1:=dz_1,\quad \phi^2:=e^{z_1}dz_2,\quad \phi^3:=e^{-z_1}dz_3,
\]
so that
\[
d\phi^1=0, \quad d\phi^2=\phi^{12}, \quad d\phi^3=-\phi^{13}.
\]
Note that $L_y^*\phi^i=\phi^i$, $i\in\{1,2,3\}$.

We now choose an explicit family of lattices. Fix an integer $n\geq1$
and set
\begin{equation}\label{eq:nakamura-gaussian-matrix}
A=A_n:=\begin{pmatrix}1+4ni&2\\2ni&1\end{pmatrix}
\in SL(2;\Z[i]).
\end{equation}
Indeed,
\[
\det A=(1+4ni)-4ni=1,
\]
and we observe that $ A\equiv I\pmod{2\Z[i]}.$
The characteristic polynomial of $A$ is
\[
t^2-(2+4ni)t+1,
\]
with $u_1$ and $u_2$ be its roots. Since $\det A=1$, they satisfy $u_1u_2=1$, and they are not real, since $\tr A=2+4ni$. Furthermore, neither root has modulus one, since, in that case, we would have $u_1=\overline{u_2}$ with sum $2\mathfrak{Re}(u_1)$, contradicting again $\tr A\notin \R$.
Consequently, exactly one root has modulus greater than one.
Denote it by $u$, choose $\lambda\in\C$ with $e^\lambda=u$, and put
\begin{equation}\label{eq:nakamura-gaussian-data}
P:=\begin{pmatrix}u^{-1}-1&2\\u-1&2\end{pmatrix},
\qquad \det P=2(u^{-1}-u)\neq0.
\end{equation}
Then
\[
\operatorname{Re}\lambda=\log|u|>0,
\qquad \operatorname{Im}\lambda\notin\pi\Z,
\]
where the second assertion follows from $u\notin\R$.
The characteristic equation gives
\begin{align}\label{eq:nakamura-gaussian-conjugacy}
P\cdot A
&=\begin{pmatrix}
    u^{-1}-1 & 2\\
    u-1 & 2
\end{pmatrix}\cdot \begin{pmatrix}
    1+4ni & 2\\
    2ni & 1
\end{pmatrix}
\\
&=\begin{pmatrix}
    (1+4ni)u^{-1}-1 & 2u^{-1}\\
    (1+4ni)u-1 & 2u
\end{pmatrix}\nonumber
\\
&=\begin{pmatrix}u^{-1}(u^{-1}-1) & 2u^{-1}\\ u(u-1) & 2u\end{pmatrix}\nonumber
\\
&=\begin{pmatrix}
    u^{-1} & 0\\ 0 & u
\end{pmatrix}\cdot P=\rho(\lambda)\cdot P.\nonumber
\end{align}
Define
\[
\Gamma':=\lambda\Z+i\pi\Z\subset\C,
\qquad \Gamma'':=P\Z[i]^2\subset\C^2.
\]
Since $\operatorname{Re}\lambda>0$, the two generators of $\Gamma'$
are linearly independent over $\R$; hence $\Gamma'$ is a lattice.
Since $P$ is invertible, $\Gamma''$ is also a lattice. Moreover,
for all $a,b\in\Z$, \eqref{eq:nakamura-gaussian-conjugacy} gives
\begin{equation}\label{eq:nakamura-gaussian-monodromy}
\rho(\lambda a+i\pi b)P=(-1)^bPA^a.
\end{equation}
As $A\in SL(2;\Z[i])$, this implies
$\rho(\Gamma')(\Gamma'')=\Gamma''$.
We therefore set
\begin{equation}\label{eq:nakamura-gaussian-lattice}
\Gamma:=\Gamma'\ltimes_\rho\Gamma''
=\left\{\left(\lambda a+i\pi b,Pm\right):
a,b\in\Z,\ m\in\Z[i]^2\right\}.
\end{equation}
Discreteness follows from that of $\Gamma'$ and $\Gamma''$.
For cocompactness, first reduce $z_1$ modulo $\Gamma'$ by left
multiplication by $(\lambda a+i\pi b,0)$, and then reduce
$(z_2,z_3)^t$ modulo $\Gamma''$ by left multiplication by $(0,Pm)$.
Every left coset therefore has a representative in the product of
two compact fundamental parallelepipeds. Hence $\Gamma$ is a lattice
and $X:=\Gamma\backslash G$ is a compact complex parallelisable
Nakamura manifold  \cite{N}.

We observe that
\begin{equation}\label{eq:nakamura-gaussian-mod-two}
(-1)^bA^a\equiv I\pmod{2\Z[i]}
\qquad\text{for all }a,b\in\Z,
\end{equation}
and 
\begin{equation}\label{eq:nakamura-gaussian-character}
e^{(z_1+\lambda)-\overline{(z_1+\lambda)}}
=\frac{u}{\bar u}\,e^{z_1-\bar z_1},
\qquad \frac{u}{\bar u}\neq1.
\end{equation}
Consequently, neither $e^{z_1-\bar z_1}$ nor
$e^{-(z_1-\bar z_1)}$ descends to $X$.
In the notation of \cite[Section~3, case~(b)]{AK}, the two base
generators have imaginary parts $\operatorname{Im}\lambda\notin\pi\Z$
and $\pi$. Thus the cohomology of $X$ is computed by the finite-dimensional
double complex in \cite[Table~10]{AK}, and its Bott-Chern cohomology
is given in \cite[Table~11]{AK}. We use this choice of lattices
throughout this subsection; the same $A$, $P$, and $\lambda$ will be
used in Subsection~\ref{subsec:heisenberg-bundle}.

Define the homomorphism $\psi\colon G\rightarrow G$ by
\[
\psi(z_1,z_2,z_3):=(z_1,-z_2,-z_3).
\]
Then $|\psi|=2$ and $\psi(\Gamma)\subset \Gamma$, i.e., $\psi$ descends to a (non-free action) on $X$. Let us denote by $\hat{X}:=X/\langle\psi\rangle$ the resulting global-quotient type orbifold. Note that
\[
\psi^*\phi^1=\phi^1, \quad \psi^*\phi^2=-\phi^2, \quad \psi^*\phi^3=-\phi^3. 
\]
From the identification $H_{BC}^{p,q}(\hat{X})=\left(H_{BC}^{p,q}(X)\right)^{\psi}$,  we obtain immediately that $H_{BC}^{0,0}(\hat{X})\cong H_{BC}^{3,3}(\hat{X})\cong \C$ and, up to complex conjugation,
\begin{align*}
H_{BC}^{1,0}(\hat{X})&\cong \C\langle [\phi^{1}]\rangle, &
H_{BC}^{2,0}(\hat{X})&\cong \C\langle [\phi^{23}]\rangle,\\
H_{BC}^{1,1}(\hat{X})&\cong \C\langle[\phi^{1\overline{1}}]\rangle, &
H_{BC}^{3,0}(\hat{X})&\cong \C\langle [\phi^{123}]\rangle,\\
H_{BC}^{2,1}(\hat{X})&\cong \C\langle [\phi^{23\overline{1}}]\rangle, &
H_{BC}^{3,1}(\hat{X})&\cong \C\langle [\phi^{123\overline{1}}]\rangle,\\
H_{BC}^{2,2}(\hat{X})&\cong \C\langle[\phi^{23\overline{23}}]\rangle &
H_{BC}^{3,2}(\hat{X})&\cong \C\langle[\phi^{123\overline{23}}]\rangle.
\end{align*}
On the other hand, from \cite[§5.2]{Kasuya}, the Dolbeault cohomology of $X$ is
\[
H_{\dbar}^{\bullet,\bullet}(X)\cong \textstyle\bigwedge^\bullet \langle\phi^1,\phi^2,\phi^3\rangle\otimes \C\langle1,\overline{\phi^1},\overline{\phi^{23}},\overline{\phi^{123}}\rangle.
\]

Since 
$$
H_{\dbar}^{\bullet,\bullet}(\hat{X})\cong H_{\dbar}^{\bullet,\bullet}(X)^{\psi}=\C\langle1,\phi^1,\phi^{23},\phi^{123}\rangle
\otimes\C\langle1,\bar\phi^1,\overline{\phi^{23}},\overline{\phi^{123}}\rangle,
$$
it is immediate to check that the identity map induces the isomorphism $H_{BC}^{\bullet,\bullet}(\hat{X})\cong H_{\dbar}^{\bullet,\bullet}(\hat{X})$, hence $\hat{X}$ satisfies the $\del\dbar$-lemma. We will prove the following result.

\begin{thm}\label{thm:5.2}
There exists a resolution $\tilde{X}$ of the complex orbifold $X/ \langle \psi\rangle$ which is a $3$-dimensional compact complex manifold such that 
\begin{itemize}
    \item[i)]$\tilde{X}$ satisfies the $\del\dbar$-Lemma;
    \item[ii)] $\tilde{X}$ is a non-K\"ahler Calabi-Yau manifold;
    \item[iii)] $\tilde X$ admits a balanced metric but no SKT metric.
\end{itemize} 
\begin{proof}

Let us start by determining explicitly the locus of fixed points $Y:=Fix_{\psi}$ of $\psi$ on $X$. By definition, it is given by the points $[z]\in X$ satisfying $\psi[z]=[z]$, or equivalently, those points $[z]\in X$ for which there exists $\gamma\in \Gamma$ such that
\[
\gamma\ast \psi(z)=z,
\]
which translates to
\[
(z_1+\gamma_1,-e^{-\gamma_1}z_2+\gamma_2, -e^{\gamma_1}z_3+\gamma_3)=(z_1,z_2,z_3).
\]
The above equations are equivalent to the system
\[
\begin{cases}
z_1\in \C, \quad \gamma_1=0,\\
2z_2=\gamma_2,\\
2z_3=\gamma_3,
\end{cases}
\]
implying that the possible transverse coordinates modulo $\Gamma''$ over each point of the base are
\[
\begin{pmatrix}z_2^0\\z_3^0\end{pmatrix}
\in\tfrac12\Gamma''/\Gamma''
=\tfrac12P\Z[i]^2/P\Z[i]^2.
\]
Choose representatives
\[
\begin{pmatrix}z_2^0\\z_3^0\end{pmatrix}
=\frac12P\varepsilon,
\qquad \varepsilon\in\{0,1,i,1+i\}^2,
\]
and keep the notation
\[
D_{z_2^0,z_3^0}:=\{[z_1,z_2^0,z_3^0]:z_1\in\C\}.
\]
For $\gamma_1=\lambda a+i\pi b\in\Gamma'$, equations
\eqref{eq:nakamura-gaussian-monodromy} and
\eqref{eq:nakamura-gaussian-mod-two} give
\[
\bigl(\rho(\gamma_1)-I\bigr)
\begin{pmatrix}z_2^0\\z_3^0\end{pmatrix}
=\frac12P\bigl((-1)^bA^a-I\bigr)\varepsilon\in\Gamma''.
\]
Thus the monodromy fixes each of these sixteen classes.
It follows that the map
\[
\C/\Gamma'\longrightarrow D_{z_2^0,z_3^0},
\qquad [z_1]\longmapsto[z_1,z_2^0,z_3^0],
\]
is well defined and biholomorphic. Indeed, its inverse is the restriction of
the projection map $[z_1,z_2,z_3]\mapsto[z_1]$.
Moreover, if two representatives $\varepsilon,\varepsilon'$ give
the same component, the lattice action implies
\[
\varepsilon'\equiv(-1)^bA^a\varepsilon
\equiv\varepsilon\pmod{2\Z[i]^2}.
\]
Since the representatives were chosen in $\{0,1,i,1+i\}^2$,
we have $\varepsilon'=\varepsilon$.
Consequently,
\[
Y=\coprod_{\varepsilon\in\{0,1,i,1+i\}^2}
D_{z_2^0,z_3^0}
\cong\coprod_{j=1}^{16}\C/(\lambda\Z+i\pi\Z).
\]
In particular, these are sixteen distinct connected components,
each fixed pointwise by $\psi$.

For a component $D:=D_{z_2^0,z_3^0}$, take local coordinates
\[
w_1=z_1,\qquad w_2=z_2-z_2^0,\qquad w_3=z_3-z_3^0.
\]
Then $D=\{w_2=w_3=0\}$ locally. Composing $\psi$ with the
lattice translation $(0,2z_2^0,2z_3^0)$ gives the local action
\[
\psi(w_1,w_2,w_3)=(w_1,-w_2,-w_3).
\]
Thus $Y$ is nonempty, has complex codimension two, and $\psi$
acts by $-I$ on its normal directions. Since $\psi$ is an involution,
it acts freely on $X\setminus Y$. Hence
\[
\{1\}\trianglelefteq\langle\psi\rangle
\]
is a good factorization. By Proposition~\ref{prop:good-factorization},
the diagram
\[
\begin{tikzcd}
X \ar[d] & Bl_YX\ar[l,"\pi"']\ar[d,"q"]\\
\hat X:=X/\langle\psi\rangle
& \tilde X:=Bl_YX/\langle\tilde\psi\rangle\ar[l]
\end{tikzcd}
\]
defines a smooth compact resolution $\tilde X\to\hat X$.

\smallskip
\noindent (i) We have already proved that $\hat X$ satisfies the
$\del\dbar$-Lemma. Each connected component of $Y$ is an elliptic
curve, hence is K\"ahler and satisfies the $\del\dbar$-Lemma.
Theorem~\ref{thm:stability-theorem}(2) therefore implies that
$\tilde X$ satisfies the $\del\dbar$-Lemma.

\smallskip
\noindent (ii) Since $\Omega=\phi^{123}$ is a global nowhere
vanishing holomorphic $(3,0)$-form, $K_X$ is holomorphically trivial.
Theorem~\ref{thm:stability-theorem}(1) then gives the
holomorphic triviality of $K_{\tilde X}$.

For the non-K\"ahler assertion, put
\[
\alpha:=\phi^{2\overline2},\qquad
\beta:=\frac{i}{2}\alpha\in\cala^{1,1}(X).
\]
The form $\beta$ is real and smooth. Since $d\phi^2=\phi^{12}$,
\[
\dbar\alpha=-\phi^2\wedge\overline{\phi^{12}},\qquad
\del\dbar\alpha=-\phi^{12\overline{12}}.
\]
It follows that
\[
T:=i\del\dbar\beta
=\frac12\phi^{12\overline{12}}
=\frac12(i\phi^{1\overline1})\wedge(i\phi^{2\overline2})
\]
is a nonzero strongly positive $(2,2)$-form on $X$.
Applying Lemma~\ref{lem:no-skt-resolution} with
$F=\langle\psi\rangle$, we conclude that $\tilde X$ admits no
SKT metric and, in particular, no K\"ahler metric. Hence
$\tilde X$ is a non-K\"ahler Calabi--Yau manifold.

\smallskip
\noindent (iii) Since the complex parallelisable
manifold $X$ is not a torus, $\tilde X$ admits a balanced
metric by Corollary~\ref{cor:parallelisable-balanced}.
The non-existence of SKT metrics was proved in (ii).

\end{proof}
\end{thm}

\begin{rmk}\label{rmk:suspension}
The threefold $\tilde X$ is a suspension of a K3 surface. Put
$T:=\C^2/\Gamma''$ and $K:=\operatorname{Km}(T)=
Bl_{Fix_{-1}}T/\langle\widetilde{-1}\rangle$. The covering of $X$
corresponding to $\Gamma''$ is $\C\times T$, and $\psi$ acts on it by
$-1$ on the second factor. The generators $\lambda$ and $i\pi$ of
$\Gamma'$ act on $T$ by $\rho(\lambda)$ and $-\I$. The latter induces
the identity on $K$. Denoting by $g$ the automorphism of $K$ induced by
$\rho(\lambda)$, we obtain a biholomorphism
\[
\tilde X\simeq(\C\times K)/\Z^2,\qquad
(z_1,x)\sim(z_1+\lambda,g(x))\sim(z_1+i\pi,x).
\]
This is the toric suspension of $(K,g,\mathrm{id})$ with respect to
$\Gamma'$ in the sense of \cite[Section~3]{FGV25}, and it is
diffeomorphic to the manifold $M(A)$ of \cite{QW18}. Since
$\det\rho(\lambda)=1$, the automorphism $g$ preserves the holomorphic
symplectic form of $K$. On $H^2(K;\C)$ its eigenvalues are $|u|^2$ and
$|u|^{-2}$, both simple, and complex numbers of modulus one, so $g$ is
hyperbolic. The holomorphic triviality of $K_{\tilde X}$ and the
existence of balanced metrics are thus instances of the results of
\cite[Section~4]{FGV25}, and the non-existence of SKT metrics is an
instance of those of \cite[Section~5]{FGV25}. The proof above derives
these properties from Section~\ref{sec:techniques} and gives, in
addition, the $\del\dbar$-Lemma.
\end{rmk}

\subsection{Complex Heisenberg bundle over \texorpdfstring{$T^1_\C$}{T1C}}\label{subsec:heisenberg-bundle} 
Let $G:=(\C^4,\ast)$ be the Lie group defined by the multiplication
\[
y\ast z=\left(z_1+y_1,e^{-y_1}z_2+y_2,e^{y_1}z_3+y_3,z_4+y_4+\frac{1}{2}e^{y_1}y_2z_3-\frac{1}{2}e^{-y_1}y_3z_2\right).
\]
Up to a Lie group isomorphism (see \cite[Section~6]{ST1}), $G$ can be presented as  $G=\C\ltimes_{\gamma}\mathbb{H}(3;\C)$, where, for every $y_1\in \C$ and $(z_2,z_3,z_4)\in \mathbb{H}(3;\C)$, we have
\[
\gamma(y_1)=\left((z_2,z_3,z_4)\mapsto (e^{-y_1}z_2,e^{y_1}z_3,z_4) \right).
\]
Set
\[
\phi^1=dz_1, \quad \phi^2=e^{z_1}dz_2, \quad \phi^3=e^{-z_1}dz_3, \quad \phi^4=dz_4-\frac{1}{2}z_2dz_3+\frac{1}{2}z_3dz_2,
\]
and
\[
Z_1=\frac{\del}{\del z_1}, \quad Z_2=e^{-z_1}\left(\frac{\del}{\del z_2}-\frac{1}{2}z_3\frac{\del}{\del z_4}\right), \quad Z_3=e^{z_1}\left(\frac{\del}{\del z_3}+\frac{1}{2}z_2\frac{\del}{\del z_4}\right), \quad Z_4=\frac{\del}{\del z_4}
\]
so that the structure equations are
\[
d\phi^1=0, \quad d\phi^2=\phi^{12}, \quad d\phi^3=-\phi^{13}, \quad d\phi^4=-\phi^{23},
\]
and the non-vanishing Lie brackets are
\[
[Z_1,Z_2]=-Z_2, \quad [Z_1,Z_3]=Z_3, \quad [Z_2,Z_3]=Z_4.
\]
Then $L_y^*\phi^i=\phi^i$, $i\in\{1,2,3,4\}$.
Fix $n\geq1$ and take exactly the matrix $A=A_n$, the matrix $P$,
and the number $\lambda$ constructed in
\eqref{eq:nakamura-gaussian-matrix}--\eqref{eq:nakamura-gaussian-data}.
In particular,
\[
\rho(\lambda)P=PA,\qquad A\equiv I\pmod{2\Z[i]},
\qquad \operatorname{Im}\lambda\notin\pi\Z,
\]
where $\rho(z_1)=\operatorname{diag}(e^{-z_1},e^{z_1})$ is the
action on the two horizontal coordinates, as in
Subsection~\ref{subsec:nakamura}.

Define
\begin{equation}\label{eq:corrected-lattice}
\Gamma:=\left\{
\left(\lambda a+i\pi b,\ P(m_1+im_2),\
\frac12\det(P)(h+ik)\right):
a,b,h,k\in\Z,\ m_1,m_2\in\Z^2\right\}.
\end{equation}
In other words, $\Gamma=\Gamma'\ltimes_{\gamma|_{\Gamma'}}\Gamma_F$,
where $\Gamma_F:=\Gamma\cap\{z_1=0\}$ carries the Heisenberg group law.
To verify that this is a subgroup, write $m=m_1+im_2$,
$h_0=h+ik$, and similarly $m',h_0'$ for a second element.
By \eqref{eq:nakamura-gaussian-monodromy},
\[
\begin{pmatrix}e^{-\lambda a-i\pi b}&0\\0&e^{\lambda a+i\pi b}\end{pmatrix}P
=(-1)^bPA^a.
\]
The multiplication in $G$ therefore gives
\[
\begin{aligned}
&\left(\lambda a+i\pi b,Pm,\tfrac12\det(P)h_0\right)
\ast\left(\lambda a'+i\pi b',Pm',\tfrac12\det(P)h_0'\right)\\
&\quad=\left(\lambda(a+a')+i\pi(b+b'),\
P\bigl(m+(-1)^bA^am'\bigr),\right.\\
&\hspace{42mm}\left.
\tfrac12\det(P)\bigl(h_0+h_0'+(-1)^b\det(m,A^am')\bigr)\right)
\in\Gamma.
\end{aligned}
\]
Moreover, the inverse of the first element is
\[
\left(-\lambda a-i\pi b,
-(-1)^bPA^{-a}m,-\tfrac12\det(P)h_0\right)\in\Gamma.
\]
Discreteness follows from the discreteness of the three coordinate lattices.
For cocompactness, reduce $z_1$ modulo $\lambda\Z+i\pi\Z$,
then $(z_2,z_3)^t$ modulo $P\Z[i]^2$, and finally $z_4$ modulo
$\frac12\det(P)\Z[i]$, using left multiplication by elements of $\Gamma$.
These reductions place every coset in a fixed compact product of closed
fundamental parallelepipeds. Hence $X:=\Gamma\backslash G$ is compact. We point out that  the first-coordinate periods are the same as in
Subsection~\ref{subsec:nakamura}. Equation
\eqref{eq:nakamura-gaussian-character} therefore shows that neither
$e^{z_1-\bar z_1}$ nor $e^{-(z_1-\bar z_1)}$ descends to $X$.

For deformations of another compact quotient of this group,
namely $M_\pi$, see \cite[Section~5]{LRT26}. The Iwasawa and
Nakamura manifolds are treated in \cite[Section~4]{LRT26}.

\begin{rmk}
The manifold $X$ admits two holomorphic fibre bundle structures.
The first is induced by the projection onto the first coordinate,
\[
p\colon X\longrightarrow T^1_\C:=\C/(\lambda\Z+i\pi\Z),
\qquad [z_1,z_2,z_3,z_4]\longmapsto[z_1].
\]
Right multiplication by $(a,0,0,0)$ sends the fibre over $[0]$
biholomorphically onto the fibre over $[a]$. To identify the typical
fibre $F$, it therefore suffices to consider the subgroup
$H:=\{z_1=0\}\subset G$, so that $F=(\Gamma\cap H)\backslash H$.

On $H$, set
\[
\begin{pmatrix}x\\y\end{pmatrix}
=P^{-1}\begin{pmatrix}z_2\\z_3\end{pmatrix},
\qquad v=\frac{z_4}{\det(P)},\qquad z=v+\frac12xy.
\]
Since
\[
z_2z_3'-z_3z_2'=\det(P)(xy'-yx'),
\]
the last coordinate of the product in the coordinates $(x,y,z)$ is
\[
v+v'+\frac12(xy'-yx')+\frac12(x+x')(y+y')
=z+z'+xy'.
\]
Thus $H$ is the complex Heisenberg group $\mathbb H(3;\C)$ with
multiplication
\[
(x,y,z)\ast(x',y',z')=(x+x',y+y',z+z'+xy').
\]
By \eqref{eq:corrected-lattice}, $x,y\in\Z[i]$ and
$v\in\tfrac12\Z[i]$ on $\Gamma\cap H$. Since
$\tfrac12xy\in\tfrac12\Z[i]$ for $x,y\in\Z[i]$, the lattice of $F$
in these coordinates is
\[
\Gamma_F=\{(x,y,z):x,y\in\Z[i],\ z\in\tfrac12\Z[i]\}.
\]
It is generated by the standard Iwasawa lattice
$\Gamma_{\mathbb I}:=\{(x,y,z):x,y,z\in\Z[i]\}$ and the two
central elements $(0,0,\tfrac12)$ and $(0,0,\tfrac i2)$.
Hence $\Gamma_{\mathbb I}$ is normal in $\Gamma_F$ and
\[
\Gamma_F/\Gamma_{\mathbb I}
\cong\bigl(\tfrac12\Z[i]\bigr)/\Z[i]\cong(\Z/2\Z)^2.
\]
In particular, $F$ is the quotient of the classical Iwasawa manifold
$\mathbb I_3$ by the free action generated by the translations
\[
[x,y,z]\longmapsto[x,y,z+\tfrac12],\qquad
[x,y,z]\longmapsto[x,y,z+\tfrac i2].
\]

Nevertheless, $F$ is not diffeomorphic to $\mathbb I_3$.
Indeed, the commutator in $\mathbb H(3;\C)$ is given by
\[
[(x,y,z),(x',y',z')]=(0,0,xy'-x'y).
\]
Taking $(x',y')=(1,0)$ and $(0,1)$ shows that a lattice element
is central if and only if $x=y=0$. Moreover, every $c\in\Z[i]$
occurs as $xy'-x'y$ by taking $(x,y)=(c,0)$ and $(x',y')=(0,1)$.
Thus
\[
\begin{aligned}
Z(\Gamma_F)&=\{(0,0,z):z\in\tfrac12\Z[i]\},\\
[\Gamma_F,\Gamma_F]&=\{(0,0,z):z\in\Z[i]\}
=Z(\Gamma_{\mathbb I})=[\Gamma_{\mathbb I},\Gamma_{\mathbb I}].
\end{aligned}
\]
In particular,
\[
\frac{Z(\Gamma_F)}{[\Gamma_F,\Gamma_F]}\cong(\Z/2\Z)^2,
\qquad
\frac{Z(\Gamma_{\mathbb I})}
{[\Gamma_{\mathbb I},\Gamma_{\mathbb I}]}=\{1\}.
\]
Thus $\Gamma_F$ and $\Gamma_{\mathbb I}$ are not isomorphic.
Since $\mathbb H(3;\C)$ is simply connected, these are precisely
the fundamental groups of $F$ and $\mathbb I_3$, respectively.

The second fibration is induced by the homomorphism
\[
\Pi\colon G\longrightarrow G_{\mathrm N},\qquad
(z_1,z_2,z_3,z_4)\longmapsto(z_1,z_2,z_3),
\]
where $G_{\mathrm N}$ is the Nakamura group of
Subsection~\ref{subsec:nakamura}. For the lattice $\Gamma_{\mathrm N}$
in \eqref{eq:nakamura-gaussian-lattice}, we have
\[
\Pi(\Gamma)=\Gamma_{\mathrm N},\qquad
\Gamma\cap\ker\Pi
=\{(0,0,0,\tfrac12\det(P)h):h\in\Z[i]\}.
\]
Thus $\Pi$ induces a holomorphic elliptic bundle
\[
X\longrightarrow X_{\mathrm N}:=\Gamma_{\mathrm N}\backslash G_{\mathrm N}
\]
with fibre $\C/(\tfrac12\det(P)\Z[i])$. Its composition with the
projection $X_{\mathrm N}\to T^1_\C$ is precisely $p$.
\end{rmk}

Define the Lie group homomorphism $\sigma\colon G\rightarrow G$ by
\[
\sigma(z_1,z_2,z_3,z_4)=(z_1,iz_2,iz_3,-z_4).
\]
Clearly, $|\sigma|=4$ and
\[
\sigma^*\phi^1=\phi^1, \quad \sigma^*\phi^2=i\phi^2, \quad \sigma^*\phi^3=i\phi^3, \quad \sigma^*\phi^4=-\phi^4.
\]
Moreover, $\sigma(\Gamma)\subset \Gamma$, hence $\sigma$ descends to a (non-free) action on $X$. Let us denote $\hat{X}=X/ \langle\sigma\rangle$ the global-quotient type orbifold thus obtained.

From the identification $H_{BC}^{p,q}(\hat{X})=\left(H_{BC}^{p,q}(X)\right)^{\sigma}$ and $\mathcal{A}^{p,q}(\hat{X})=\left(\mathcal{A}^{p,q}(X)\right)^{\sigma}$, we obtain immediately that $H_{BC}^{0,0}(\hat{X})\cong H_{BC}^{4,4}(\hat{X})\cong \C$. The calculation below gives, up to complex conjugation,
\begin{align*}
&H_{BC}^{1,0}(\hat{X})\cong\C\langle[\phi^1]\rangle, & &H_{BC}^{1,1}(\hat{X})\cong\C\langle[\phi^{1\overline{1}}]\rangle,\\
&H_{BC}^{3,0}(\hat{X})\cong\C\langle[\phi^{234}]\rangle, 
& &H_{BC}^{4,0}(\hat{X})\cong\C\langle[\phi^{1234}]\rangle,\\
& H_{BC}^{3,1}(\hat{X})\cong\C\langle[\phi^{234\overline{1}}]\rangle, 
& &H_{BC}^{4,1}(\hat{X})\cong\C\langle[\phi^{1234\overline{1}}]\rangle,\\
& H_{BC}^{3,3}(\hat{X})\cong\C\langle[\phi^{234\overline{234}}]\rangle, &
&H_{BC}^{4,3}(\hat{X})\cong\C\langle[\phi^{1234\overline{234}}]\rangle.
\end{align*}

We now justify the cohomology representatives displayed above for
the lattice \eqref{eq:corrected-lattice}.
The characters of the semisimple part of the adjoint
representation of $G$ are
\[
\alpha_1=1,\qquad \alpha_2=e^{-z_1},\qquad
\alpha_3=e^{z_1},\qquad \alpha_4=1.
\]
For $I\subseteq\{1,2,3,4\}$, write
$\alpha_I:=\prod_{j\in I}\alpha_j$ and 
$\phi^I:=\bigwedge_{j\in I}\phi^j$.
By the construction in \cite[Section~2.6, Theorem~2.20]{AK},
the antiholomorphic complex associated with $\Gamma$ is
\[
B_\Gamma^\bullet
=
\C\left\langle
\frac{\overline{\alpha_I}}{\alpha_I}\,
\overline{\phi^I}:
\left.\frac{\overline{\alpha_I}}{\alpha_I}\right|_\Gamma=1
\right\rangle.
\]
In our case, the possible coefficient functions are
\[
1,\qquad e^{z_1-\bar z_1},\qquad e^{-(z_1-\bar z_1)},
\]
of which the last two are not periodic with respect to
$\Gamma$, as we proved in \eqref{eq:nakamura-gaussian-character}. The condition in the definition of $B_\Gamma^\bullet$
therefore holds precisely when $\alpha_I=1$, that is, when $I$
contains both $2,3$ or neither of them. As a consequence, we set
\[
B^{\bullet}:=\overline{B_{\Gamma}^{\bullet}}=\C\langle1,\phi^1,\phi^4,\phi^{14},\phi^{23},
\phi^{123},\phi^{234},\phi^{1234}\rangle. 
\]
If $V^{\bullet}:=\bigwedge^{\bullet}\langle\phi^{1},\phi^2,\phi^3,\phi^4\rangle$, then the double complex of
\cite[Section~2.6, equation~(7)]{AK} is
\[
C^{p,q}
=
(V^p\otimes\bar B^q)+(B^p\otimes\bar V^q)
\subseteq\mathcal A^{p,q}(X),
\]
where $\alpha\otimes\bar\beta$ is identified with
$\alpha\wedge\bar\beta$. By
\cite[Corollary~2.21 and Theorem~2.22]{AK}, its inclusion induces an isomorphism in 
Dolbeault and Bott-Chern cohomology and it also computes Aeppli
cohomology, since the $\C$-antilinear Hodge star for the Hermitian metric
making $\{\phi^j\}$ orthonormal preserves $C$.

We next determine the $\sigma$-invariant part of $C$. Recall that
\[
\sigma^*\phi^1=\phi^1,\qquad
\sigma^*\phi^2=i\phi^2,\qquad
\sigma^*\phi^3=i\phi^3,\qquad
\sigma^*\phi^4=-\phi^4.
\]
Consequently, if
\[
\mathcal D:=\C\langle1,\phi^1,\phi^{234},\phi^{1234}\rangle,
\qquad
\mathcal K:=\C\langle\phi^4,\phi^{23},\phi^{14},\phi^{123}\rangle,
\]
then
\[
B=\mathcal D\oplus\mathcal K,\qquad
\sigma^*|_{\mathcal D}=\operatorname{id},\qquad
\sigma^*|_{\mathcal K}=-\operatorname{id}.
\]
Every monomial of $V$ outside $B$ contains exactly one of $\phi^2$
and $\phi^3$, so its $\sigma^*$-eigenvalue is $\pm i$. Since each
summand of $C$ has at least one factor in $B$ or $\bar B$, and
$\alpha\wedge\bar\beta$ is invariant precisely when the two eigenforms
$\alpha$ and $\beta$ have the same eigenvalue, we obtain
\[
C^\sigma
=
(\mathcal D\otimes\overline{\mathcal D})
\oplus
(\mathcal K\otimes\overline{\mathcal K}).
\]
All the generators of $\mathcal D$ are closed, so that both $\del$ and $\dbar$ vanish on
$\mathcal D\otimes\overline{\mathcal D}$.
On $\mathcal K$, the only nonzero differentials are
\[
\del\phi^4=-\phi^{23},
\qquad
\del\phi^{14}
=-\phi^1\wedge\del\phi^4
=\phi^{123}.
\]
Thus, putting
$u_1:=\phi^4,\ v_1:=-\phi^{23},\
u_2:=\phi^{14},\ v_2:=\phi^{123}$,
we have
\[
\del u_j=v_j,\qquad \del v_j=0,
\]
and $\mathcal K=\mathcal K_1\oplus\mathcal K_2$, where
$\mathcal K_j:=\C\langle u_j,v_j\rangle$ for $j=1,2$.
Thus
\[
 \mathcal K\otimes\overline{\mathcal K}
 =\bigoplus_{j,k=1}^2\mathcal K_j\otimes\overline{\mathcal K_k}.
\]
For each pair $(j,k)$ the corresponding summand has basis
\[
e_{00}=u_j\wedge\bar u_k,\qquad
e_{10}=v_j\wedge\bar u_k,\qquad
e_{01}=u_j\wedge\bar v_k,\qquad
e_{11}=v_j\wedge\bar v_k.
\]
Let $p:=\deg u_j$. For an element
$
\xi=a e_{00}+b e_{10}+c e_{01}+d e_{11}$,
the Leibniz rule gives
\[
\del\xi=a e_{10}+c e_{11},\qquad
\dbar\xi=(-1)^p(a e_{01}-b e_{11}),\qquad
\del\dbar\xi=(-1)^p a e_{11}.
\]
It follows that, on each of these four subcomplexes,
\[
\begin{aligned}
\ker\del\cap\ker\dbar
&=\C e_{11}
=\operatorname{im}\del\dbar,\\
\ker\del\dbar
&=\C\langle e_{10},e_{01},e_{11}\rangle
=\operatorname{im}\del+\operatorname{im}\dbar,\\
\ker\dbar
&=\C\langle e_{01},e_{11}\rangle
=\operatorname{im}\dbar.
\end{aligned}
\]
Therefore $\mathcal K\otimes\overline{\mathcal K}$ contributes
no Bott-Chern, Aeppli or Dolbeault cohomology.

Finally, the inclusion of $C$ into $\mathcal A^{\bullet,\bullet}(X)$
is $\sigma$-equivariant and averaging representatives and primitives over the action of $\sigma^*$ shows that taking invariants commutes with each of these
cohomologies. Since orbifold forms
on $\hat X=X/\langle\sigma\rangle$ are precisely the invariant
forms on $X$, we obtain
\[
H_\sharp^{p,q}(\hat X)
\cong H_\sharp^{p,q}(C^\sigma),
\qquad \sharp\in\{BC,A,\dbar\}.
\]
The preceding calculation therefore shows that all three
cohomologies have bases represented by
\[
\alpha\wedge\bar\beta,
\qquad
\alpha,\beta\in
\{1,\phi^1,\phi^{234},\phi^{1234}\}.
\]
The natural maps between these cohomologies send each displayed
representative to itself. In particular, $\hat X$ satisfies
the $\del\dbar$-Lemma.

We can prove the following.
\begin{thm}\label{thm:5.3}
There exists a smooth resolution $\tilde{X}$ of the complex orbifold $X/ \langle \sigma\rangle$ which is a $4$-dimensional compact complex manifold such that 
\begin{itemize}
    \item[i)]$\tilde{X}$ satisfies the $\del\dbar$-Lemma;
    \item[ii)] $\tilde{X}$ is a non-K\"ahler Calabi-Yau manifold;
    \item[iii)] $\tilde X$ admits a balanced metric but no SKT metric.
\end{itemize}
\end{thm}
\begin{proof}
First of all, we provide an explicit construction of a smooth resolution of $\hat{X}$. We first look at the fixed points of the action of $\psi:=\sigma^2$, which acts on $\C^4$ as $\psi(z_1,z_2,z_3,z_4)=(z_1,-z_2,-z_3,z_4)$. Let $[z]\in X$ and suppose that $\psi [z]=[z]$. Equivalently, there exists $\gamma\in\Gamma$ such that
\[
\gamma\ast\psi(z)=z,
\]
which can be rewritten as
\[
\bigl(\gamma_1+z_1,-e^{-\gamma_1}z_2+\gamma_2,
-e^{\gamma_1}z_3+\gamma_3,z_4+\gamma_4-\tfrac12e^{\gamma_1}\gamma_2z_3
+\tfrac12e^{-\gamma_1}\gamma_3z_2\bigr)
=(z_1,z_2,z_3,z_4).
\]

We derive immediately that
\begin{align*}
    \begin{cases}
        \gamma_1=0, \quad z_1\in\C,\\
        \gamma_2=2z_2,\\
        \gamma_3=2z_3,\\
        \gamma_4=0, \quad z_4\in \C,
    \end{cases}
\end{align*}
yielding that
\[
Fix_{\psi}=\bigcup_{z_2^0,z_3^0}\{[z_1,z_2^0,z_3^0,z_4]: z_1,z_4\in \C, (z_2^0,z_3^0)=\frac12(\gamma_2,\gamma_3), \quad \text{for}\, (\gamma_2,\gamma_3)\in P\Z[i]^2\}.
\]
We claim that $Fix_\psi$ consists of sixteen disjoint complex
two-dimensional tori. Set $D_{z_2^0,z_3^0}:=\{[z_1,z_2^0,z_3^0,z_4]\}$. Observe that two representatives
\[
\begin{pmatrix}z_2^0\\z_3^0\end{pmatrix}=\frac12Pm,
\qquad
\begin{pmatrix}w_2^0\\w_3^0\end{pmatrix}=\frac12Pm',
\qquad m,m'\in\Z[i]^2,
\]
coincide modulo $\Gamma''$ if and only if $m-m'\in2\Z[i]^2$.
Hence, we can assume that
\[
\begin{pmatrix}z_2^0\\z_3^0\end{pmatrix}
=\frac12Pm,\qquad
m\in\{0,1,i,1+i\}^2.
\]
Moreover, for every $\gamma_1=\lambda a+i\pi b\in\Gamma'$,
we have
\begin{align*}
\rho(\gamma_1)
\begin{pmatrix}z_2^0\\z_3^0\end{pmatrix}
-\begin{pmatrix}z_2^0\\z_3^0\end{pmatrix}
&=\frac12P\bigl((-1)^bA^a-I\bigr)m\\
&\in P\Z[i]^2=\Gamma'',
\end{align*}
since $A\equiv I\pmod2$. Thus, no two of the sixteen
submanifolds $D_{z_2^0,z_3^0}$ are identified by the action
of $\Gamma$.

Since $\frac12\Gamma''$ is discrete, each
$D_{z_2^0,z_3^0}$ is open in $Fix_\psi$ and, being connected,
is a connected component thereof. In particular, it is compact.
Finally, since
\[
T^{1,0}D_{z_2^0,z_3^0}
=\langle Z_1|_{D_{z_2^0,z_3^0}},
Z_4|_{D_{z_2^0,z_3^0}}\rangle
\]
and $[Z_1,Z_4]=0$, each $D_{z_2^0,z_3^0}$ is a compact
complex parallelisable manifold with abelian Lie algebra,
and hence a complex two-dimensional torus.

Since the components of $Y := Fix_{\psi}$ are pairwise disjoint, we can describe the blow-up along
$Y$ near each component separately. Fix $D := D_{z_2^0,z_3^0}$ and a point $p = [z^0_
1, z^0_
2 , z^0_
3 , z^0_
4 ] \in D$. Set
$g_0 := (0, z^0_
2 , z^0_
3 , z^0_
4 ) \in G$. We choose local coordinates near $p$ by writing a representative $z$ of a nearby
point as
$z = g_0 \ast (w_1, w_3, w_4, w_2)$. Indeed, by the
group law,
\[
w_1=z_1, \quad w_3=z_2-z_2^0, \quad w_4=z_3-z_3^0,\quad  w_2=z_4-z_4^0-\tfrac12(z_2^0w_4-z_3^0w_3).
\]
Since $[g_0] \in D$ and $\psi$ is a group automorphism, we have
\[\psi([z]) = [\psi(g_0) \ast \psi(w_1, w_3, w_4, w_2)]=[g_0\ast (w_1,-w_3,-w_4,w_2)].
\]
Thus, in the coordinates $\{w_j\}$, we have that, locally, the torus can be described as $D=\{w_3=w_4=0\}$ and $\psi(w_1,w_2,w_3,w_4)=(w_1,w_2,-w_3,-w_4)$.  Let $\Delta\subset \C^4$ be a sufficiently small ball centered at $(z_1^0,0,0,0)$ and set

\[
V:=\Delta\cap \{w_3=0,w_4=0\}.
\]
As usual, we define the local model of the blow-up $\pi\colon \mathit{Bl}_D X\to X$ as
\[
\tilde{\Delta}:=\{\left((w_1,w_2,w_3, w_4),[l_3:l_4]\right)\in \Delta\times \mathbb{CP}^1: w_3l_4=w_4l_3\}\subset \Delta\times \mathbb{CP}^1.
\]
Note that the exceptional divisor $E=\pi^{-1}(D)$ is isomorphic to $\mathbb{P}(N_{D|X})$. In particular, $\pi^{-1}(V)=\{((w_1,w_2,0,0),[l_3:l_4])\in V\times \mathbb{CP}^1\}=V\times \mathbb{CP}^1$. Now, since $X$ is complex parallelisable, the bundle $N_{D|X}$ over $D$ is trivialized holomorphically by the classes of $Z_2|_D,Z_3|_D$ modulo $T^{1,0}D=\langle Z_1|_D,Z_4|_D\rangle$. As a consequence, also $E=\mathbb{P}(N_{D|X})$ is trivial over $D$. More precisely, $E\simeq D\times\mathbb{CP}^1$.

On the locus $\tilde{\Delta}$ we have the local standard charts
\begin{equation}\label{eq:tildeU3}
\tilde{U}^{(3)}=\{l_3\neq 0\}, \quad \zeta_1^{(3)}=w_1,\quad \zeta_2^{(3)}=w_2, \quad\zeta_3^{(3)}=w_3, \quad \zeta_4^{(3)}=\frac{l_4}{l_3},
\end{equation}
and 
\begin{align*}
\tilde{U}^{(4)}=\{l_4\neq 0\}, \quad \zeta_1^{(4)}=w_1,\quad \zeta_2^{(4)}=w_2, \quad\zeta_3^{(4)}=\frac{l_3}{l_4}, \quad \zeta_4^{(4)}=w_4.
\end{align*}

Since $\psi$ fixes $D$, by Lemma \ref{lemma:blow-up} it induces an automorphism $\tilde{\psi}$ on $\mathit{Bl}_DX$ which satisfies $\psi\circ \pi=\pi\circ \tilde{\psi}$ and  fixes the exceptional divisor $E$. On $\tilde\Delta=Bl_V\Delta$, in the chart $\tilde U^{(3)}$, we have
\[
\tilde{\psi}(\zeta_1^{(3)},\zeta_2^{(3)},\zeta_3^{(3)},\zeta_4^{(3)})=(\zeta_1^{(3)},\zeta_2^{(3)},-\zeta_3^{(3)},\zeta_4^{(3)}).
\]
As in the proof of Proposition \ref{prop:good-factorization},  setting $t_i:=\zeta_i^{(3)}$ for $i\in\{1,2,4\}$ and $t_3:=(\zeta_3^{(3)})^2$, we obtain holomorphic coordinates for $\tilde{U}^{(3)}/\langle\tilde{\psi} \rangle$.

We determine the induced action of $\sigma$ on $Bl_{Y}X/\langle\tilde{\psi}\rangle$.
On the sixteen components of $Y$, its action is
\[
\sigma(D_{z_2^0,z_3^0})=D_{iz_2^0,iz_3^0}.
\]
Since multiplication by $i$ modulo $2\mathbb Z[i]$ fixes $0$ and $1+i$ and interchanges $1$ and $i$, we have
\[
im\equiv m\pmod{2\mathbb Z[i]^2}
\quad\Longleftrightarrow\quad
m\in\{0,1+i\}^2.
\]
Hence, $\sigma$ preserves precisely the four complex tori corresponding to
\[
\begin{pmatrix}z_2^0\\z_3^0\end{pmatrix}
=\frac{1+i}{2}P\epsilon,\qquad
\epsilon\in\{0,1\}^2,
\]
and interchanges the remaining twelve in pairs, since $\sigma^2=\psi$ acts trivially on $Y$.

We now determine the fixed points of $\sigma$ on each of the
four preserved tori. Fix $\epsilon\in\{0,1\}^2$ and set
\[
v:=\begin{pmatrix}z_2^0\\z_3^0\end{pmatrix}
=\frac{1+i}{2}P\epsilon,\qquad
D:=D_{z_2^0,z_3^0}.
\]
A point $[z_1,z_2^0,z_3^0,z_4]\in D$ is fixed by $\sigma$ if
and only if there exists $\gamma\in\Gamma$ such that
\[
\gamma\ast(z_1,iz_2^0,iz_3^0,-z_4)
=(z_1,z_2^0,z_3^0,z_4).
\]
By the group law, this is equivalent to
\[
\begin{cases}
\gamma_1=0,\\
\gamma_2=(1-i)z_2^0,\\
\gamma_3=(1-i)z_3^0,\\
\gamma_4=2z_4,
\end{cases}
\]
since $\gamma_2z_3^0-\gamma_3z_2^0=0$.
As $(1-i)v=P\epsilon\in\Gamma''$, the only condition is
\[
2z_4\in\frac{\det(P)}2\Z[i].
\]
Hence, modulo $\frac{\det(P)}2\Z[i]$, we have
\[
z_4^0=\frac{\det(P)}4\kappa,\qquad
\kappa\in\{0,1,i,1+i\}.
\]

We claim that these four choices of $z_4^0$ give rise to
four disjoint elliptic curves in $D$.
Indeed, suppose that
\[
\gamma\ast(z_1,v,z_4^0)=(z_1',v,w_4^0)
\]
for some $\gamma\in\Gamma$, with
$\gamma_1=\lambda a+i\pi b$. Then
\[
\begin{pmatrix}\gamma_2\\\gamma_3\end{pmatrix}
=v-\rho(\gamma_1)v,
\]
and, consequently,
\begin{align*}
w_4^0-z_4^0
&=\gamma_4+\frac12
\det\bigl(v-\rho(\gamma_1)v,\rho(\gamma_1)v\bigr)\\
&=\gamma_4+\frac12\det\bigl(v,\rho(\gamma_1)v\bigr)\\
&=\gamma_4+\frac{(-1)^bi\det(P)}4
\det(\epsilon,A^a\epsilon)\in\frac{\det(P)}2\Z[i],
\end{align*}
where the last inclusion follows from
$A^a\epsilon\equiv\epsilon\pmod 2$.
Conversely, for every $\gamma_1\in\Gamma'$, the above
central term can be cancelled by a suitable choice of
$\gamma_4\in\frac{\det(P)}2\Z[i]$.
Therefore, $Fix_\sigma$ consists of sixteen disjoint
elliptic curves
\[
B_{\epsilon,\kappa}:=
\left\{[z_1,z_2^0,z_3^0,z_4^0]:z_1\in\C\right\}
\cong\C/\Gamma',
\qquad
\epsilon\in\{0,1\}^2,\quad
\kappa\in\{0,1,i,1+i\}.
\]

Fix now a point
$p=[z_1^0,z_2^0,z_3^0,z_4^0]\in B_{\epsilon,\kappa}$
and consider the local coordinates $w_j$ introduced above.
Since $[g_0]=[0,z_2^0,z_3^0,z_4^0]\in B_{\epsilon,\kappa}$,
we have $[\sigma(g_0)]=[g_0]$. Hence,
\begin{align*}
\sigma([z])
&=[\sigma(g_0)\ast\sigma(w_1,w_3,w_4,w_2)]\\
&=[g_0\ast(w_1,iw_3,iw_4,-w_2)].
\end{align*}
Thus, in the coordinates $w_j$, we have
\[
\sigma(w_1,w_2,w_3,w_4)
=(w_1,-w_2,iw_3,iw_4).
\]
Since $\sigma$ preserves $Y$ and commutes with $\psi$,
it lifts to an automorphism $\tilde\sigma$ of $Bl_YX$
commuting with $\tilde\psi$, and hence induces an
involution $\sigma'$ on $Bl_YX/\langle\tilde\psi\rangle$.

In the chart $\tilde U^{(3)}$ the blow-up map is given by
\[
w_1=\zeta_1^{(3)},\qquad
w_2=\zeta_2^{(3)},\qquad
w_3=\zeta_3^{(3)},\qquad
w_4=\zeta_3^{(3)}\zeta_4^{(3)}.
\]
Since $\sigma$ acts by multiplication by $i$ on both $w_3$
and $w_4$, its lift acts trivially on the projective coordinate
$[l_3:l_4]$. Hence,
\[
\tilde\sigma(\zeta_1^{(3)},\zeta_2^{(3)},
\zeta_3^{(3)},\zeta_4^{(3)})
=(\zeta_1^{(3)},-\zeta_2^{(3)},
i\zeta_3^{(3)},\zeta_4^{(3)}).
\]
Recalling that the holomorphic coordinates on
$\tilde U^{(3)}/\langle\tilde\psi\rangle$ are given by
\[
t_j=\zeta_j^{(3)},\quad j\in\{1,2,4\},
\qquad t_3=(\zeta_3^{(3)})^2,
\]
we obtain
\begin{align}\label{eq:sigma_first_blow-up_local}
\sigma'(t_1,t_2,t_3,t_4)
&=(\zeta_1^{(3)},-\zeta_2^{(3)},
(i\zeta_3^{(3)})^2,\zeta_4^{(3)})\nonumber\\
&=(t_1,-t_2,-t_3,t_4).
\end{align}
Consequently, the fixed locus of $\sigma'$ in this chart
is given by $\{t_2=t_3=0\}$.
The same computation in the other chart shows that the whole
projective line over each point of $\operatorname{Fix}_\sigma$ is fixed.
To see that there are no other fixed points, let
$p\in\operatorname{Bl}_Y X$. Since $\tilde\psi=\tilde\sigma^2$, we have
\begin{align*}
\sigma'([p]_{\tilde\psi})=[p]_{\tilde\psi}
&\Longleftrightarrow
\tilde\sigma(p)=p \quad\text{or}\quad
\tilde\sigma(p)=\tilde\sigma^2(p)\\
&\Longleftrightarrow \tilde\sigma(p)=p.
\end{align*}
Moreover, since $\pi\circ\tilde\sigma=\sigma\circ\pi$,
we have
\[
Fix_{\tilde\sigma}\subseteq\pi^{-1}(Fix_\sigma).
\]
The reverse inclusion follows from the fact that
$\tilde\sigma$ acts trivially on the projective fibres
over $Fix_\sigma$, as shown above. Hence,
\[
Fix_{\tilde\sigma}
=\pi^{-1}(Fix_\sigma)
=\coprod_{\epsilon,\kappa}
\mathbb P(N_{Y|X}|_{B_{\epsilon,\kappa}}).
\]
Since $\tilde\psi$ fixes the exceptional divisor pointwise
and $N_{Y|X}$ is holomorphically trivial, we conclude that
\[
Y':=Fix_{\sigma'}
=\coprod_{\epsilon,\kappa} A_{\epsilon,\kappa}
\cong\coprod_{j=1}^{16}
(T^1_\C\times\mathbb{CP}^1),
\]
where $A_{\epsilon,\kappa}$ denotes the image of
$\pi^{-1}(B_{\epsilon,\kappa})$ in
$Bl_YX/\langle\tilde\psi\rangle$.

We are now in the position of applying the results of Section~\ref{sec:techniques}.
Set $Y:=Fix_\psi$ and
\[
X':=Bl_YX/\langle\tilde\psi\rangle,\qquad
\tilde X:=Bl_{Y'}X'/\langle\tilde{\sigma'}\rangle.
\]
The local actions calculated above are
\[
\psi(w_1,w_2,w_3,w_4)=(w_1,w_2,-w_3,-w_4),
\qquad
\sigma'(t_1,t_2,t_3,t_4)=(t_1,-t_2,-t_3,t_4).
\]
Both fixed loci are nonempty and have complex codimension two;
the corresponding involutions act by $-I$ on the normal directions
and freely outside their fixed loci. Therefore
\[
\{1\}\trianglelefteq\langle\psi\rangle
\trianglelefteq\langle\sigma\rangle
\]
is a good factorization. Proposition~\ref{prop:good-factorization}
shows that $X'$ and $\tilde X$ are smooth compact complex manifolds
and that the following diagram gives a resolution $\tilde X\to\hat X$:
\[
\begin{tikzcd}
X \ar[d] & Bl_{Fix_\psi}X\ar[l,"\pi"']\ar[d,"q_1"'] & \\
X/\langle\psi\rangle\ar[d]
& Bl_{Fix_\psi}X/\langle\tilde\psi\rangle=:X'\ar[l]\ar[d]
& Bl_{Fix_{\sigma'}}X'\ar[l,"\epsilon"']\ar[d,"q_2"']\\
\hat X:=X/\langle\sigma\rangle
& X'/\langle\sigma'\rangle\ar[l]
& Bl_{Fix_{\sigma'}}X'/\langle\tilde{\sigma'}\rangle=:\tilde X\ar[l]
\end{tikzcd}
\]

\smallskip
\noindent (i) The cohomological calculation above proves that
$\hat X$ satisfies the $\del\dbar$-Lemma. Moreover, the centers are
\[
Y=\coprod_{(z_2^0,z_3^0)}D_{z_2^0,z_3^0},
\qquad
Y'\cong\coprod_{j=1}^{16}(T^1_{\C}\times\mathbb{CP}^1),
\]
where the first union runs over the sixteen pairs chosen above
and each $D_{z_2^0,z_3^0}$ is a two-dimensional complex torus.
Each connected component is compact K\"ahler, so both centers
satisfy the $\del\dbar$-Lemma. Theorem~\ref{thm:stability-theorem}(2)
therefore gives the $\del\dbar$-Lemma on $\tilde X$.

\smallskip
\noindent (ii) The form $\Omega=\phi^{1234}$ is a global nowhere
vanishing holomorphic $(4,0)$-form on $X$. Thus $K_X$ is
holomorphically trivial, and Theorem~\ref{thm:stability-theorem}(1)
implies that $K_{\tilde X}$ is holomorphically trivial.

To exclude K\"ahler metrics, consider the real smooth $(2,2)$-form
\[
\alpha:=\phi^{14\overline{14}},\qquad \beta:=\alpha.
\]
The structure equations give
\[
\del\phi^{14}=\phi^{123},\qquad
\dbar\alpha=\phi^{14}\wedge\overline{\phi^{123}},\qquad
\del\dbar\alpha=\phi^{123\overline{123}}.
\]
Consequently,
\[
T:=i\del\dbar\beta
=i\phi^{123\overline{123}}
=(i\phi^{1\overline1})\wedge(i\phi^{2\overline2})
\wedge(i\phi^{3\overline3})
\]
is a nonzero strongly positive $(3,3)$-form on $X$.
Lemma~\ref{lem:no-skt-resolution}, applied with
$F=\langle\sigma\rangle$, implies that $\tilde X$ admits no SKT
metric and hence no K\"ahler metric. This proves (ii).

\smallskip
\noindent (iii) Since $d\phi^2=\phi^{12}\neq0$, the complex parallelisable
manifold $X$ is not a torus. Thus $\tilde X$ admits a balanced
metric by Corollary~\ref{cor:parallelisable-balanced}.
The non-existence of SKT metrics was proved in (ii).
\end{proof}

\subsection{Homotopy types of the resolutions}\label{subsec:homotopy}
\begin{prop}\label{prop:resolution-homotopy-types}
In each of Subsections~\ref{subsec:nakamura}
and~\ref{subsec:heisenberg-bundle}, let $\tilde X_n$ be the resolution
constructed for $A=A_n$, $n\geq1$. Then $\pi_1(\tilde X_n)\simeq\Z^2$ for all $n$.
The manifolds $\tilde X_n$ and $\tilde X_m$
are homotopy equivalent if and only if $n=m$. Moreover, none of these
manifolds is homotopy equivalent to a compact K\"ahler manifold.
\end{prop}

\begin{proof}
Write $u_n=e^\lambda$, $r_n=|u_n|>1$ and
$t_n=\operatorname{tr}A_n=u_n+u_n^{-1}=2+4ni$.
Since $|t_n\pm2|=|u_n\pm1|^2/r_n$, we have
\[
 r_n+r_n^{-1}=\tfrac12\bigl(|t_n-2|+|t_n+2|\bigr)
 =2n+2\sqrt{n^2+1}.
\]
Thus $r_n$ is strictly increasing.

Let $X_n=\Gamma_n\backslash G$ be the manifold before taking the
finite quotient. Since $G$ is simply connected, $\pi_1(X_n)\simeq\Gamma_n$.
Put
\[
 H:=\{z_1=0\}\subset G,\qquad \Gamma_F:=\Gamma_n\cap H,\qquad
 F:=\Gamma_F\backslash H.
\]
The projection onto the first coordinate gives a bundle
$X_n\to\C/\Gamma'$ with fibre $F$. Its pullback to $\C$ is
$\Gamma_F\backslash G=\C\times F$.

Writing $v=(z_2,z_3)^t$, the generators of $\Gamma_n/\Gamma_F$
translate $z_1$ by $\lambda$ and $i\pi$ and act on $v$ by
$D_n=\operatorname{diag}(u_n^{-1},u_n)$ and $-I$, respectively.
In Subsection~\ref{subsec:heisenberg-bundle} they leave $z_4$ unchanged.

Both maps commute with the finite action on $F$. The inverse images of the blow-up centers
are products with $\mathbb C$, since the finite action
is fibrewise and independent of $z_1$. Blowing up and taking the
indicated quotients therefore gives $\mathbb C\times Z$, where $Z$
is the resolution of the fibre quotient obtained by the same steps.
The transformation corresponding to $i\pi$ acts on $F$ as
$\psi$. Hence it induces the identity on $Z$, since at the first
step we take the quotient by $\langle\tilde\psi\rangle$.
Denote by $g_n$ the automorphism of $Z$ induced by $D_n$.
Writing $z_1=b\lambda+i\pi a$ with $a,b\in\mathbb R$, we obtain
a diffeomorphism
\[
 \tilde X_n\simeq (S^1\times\R\times Z)/{\sim},
 \qquad (a,b,x)\sim(a,b+1,g_n(x)).
\]

We claim that $Z$ is simply connected. Let $Y_F:=Fix_\psi\subset F$,
let $\tilde Y_F\subset H$ be its preimage and put
\[
 B_F:=Bl_{Y_F}F,\qquad Z_1:=B_F/\langle\tilde\psi\rangle .
\]
Then $Z=Z_1$ in Subsection~\ref{subsec:nakamura}, whereas in
Subsection~\ref{subsec:heisenberg-bundle} $Z$ is the quotient of a
blow-up $B'$ of $Z_1$ by the lift of the involution $\sigma'$.
Blowing up along a submanifold of codimension at least two does not change
the fundamental group. As $H$ is simply connected, so is
$\tilde B:=Bl_{\tilde Y_F}H$, which is therefore the universal cover of
$B_F$. The group $L:=\Gamma_F\rtimes\langle\psi\rangle$ acts on $H$ by
$(\gamma,\psi^j)\cdot z=\gamma\ast\psi^j(z)$. This action preserves
$\tilde Y_F$, lifts to $\tilde B$, and $\tilde B/L=Z_1$. It is properly
discontinuous, since $\Gamma_F$ acts by deck transformations and has index
two in $L$. By Armstrong's theorem \cite{Arm68},
$\pi_1(Z_1)\simeq L/N$, where $N$ is the normal subgroup generated by the
elements of $L$ having a fixed point in $\tilde B$.

If $(\gamma,\psi)$ fixes $z\in H$, then $z\in\tilde Y_F$ and
$(\gamma,\psi)$ acts by $-\I$ on the normal space to $\tilde Y_F$ at $z$.
Hence it fixes the exceptional line over $z$ pointwise, and
$(\gamma,\psi)\in N$. Write $\gamma=(w,c)$, where $w\in\Gamma''$ and the
central coordinate $c$ is absent in Subsection~\ref{subsec:nakamura}.
The equation $\gamma\ast\psi(z)=z$ reads
\[
 2v=w,\qquad c=\tfrac12\det(w,v)=0 .
\]
It is solvable for every $w\in\Gamma''$ when $c=0$. Thus
$((w,0),1)=((w,0),\psi)(1,\psi)^{-1}\in N$ for all $w\in\Gamma''$, which
proves $N=L$ in Subsection~\ref{subsec:nakamura}. In
Subsection~\ref{subsec:heisenberg-bundle} we also have
\[
 (w,0)\ast(w',0)\ast(w+w',0)^{-1}=\bigl(0,\tfrac12\det(w,w')\bigr).
\]
Taking $w=P(h,0)^t$ and $w'=P(0,1)^t$ with $h\in\Z[i]$ gives all the central
elements $\bigl(0,\tfrac12\det(P)h\bigr)$ of $\Gamma_F$. Hence $N=L$ again,
and $Z_1$ is simply connected in both cases.

In Subsection~\ref{subsec:heisenberg-bundle} the blow-up $B'$ of $Z_1$ is
then simply connected as well, and $Z$ is its quotient by an
involution with fixed points. Armstrong's theorem gives $\pi_1(Z)=1$.
The bundle $\tilde X_n\to\C/\Gamma'$ therefore has simply connected
fibre $Z$, and its homotopy exact sequence yields
\[
 \pi_1(\tilde X_n)\xrightarrow{\ \simeq\ }
 \pi_1(\C/\Gamma')\simeq\Z^2.
\]
In particular, $\C\times Z$ is the universal cover of $\tilde X_n$.

In Subsection~\ref{subsec:nakamura}, passing to the coordinates $P^{-1}v$ identifies
$F$ with $T=\mathbb C^2/\mathbb Z[i]^2$ and $D_n$ with $A_n$.
Since $\psi$ acts by $-I$, the surface $Z$ is the Kummer surface
$\operatorname{Km}(T)$. Thus $\tilde X_n$ is diffeomorphic to
$M(A_n)$ of \cite[Proposition~3.1]{QW18}. For the Hermitian geometry of these
suspensions, see \cite[Sections~5--6]{FGV25}.
As $|t_n|>2$, the remaining assertions in this case follow from
\cite[Theorems~1.1(8) and~1.2]{QW18}.

In Subsection~\ref{subsec:heisenberg-bundle}, $Z$ is the resolution of $F/\langle\sigma\rangle$.
We compute the spectral radius on $H^2(Z;\mathbb C)$.
On $F$ put
\[
 \alpha=dz_2,\qquad \beta=dz_3,\qquad
 \delta=dz_4-\tfrac12(z_2\,dz_3-z_3\,dz_2).
\]
These forms and their conjugates compute de Rham cohomology by
Nomizu's theorem \cite{Nom54}. We have
$d\delta=-\alpha\wedge\beta$ and
$\sigma^*(\alpha,\beta,\delta)=(i\alpha,i\beta,-\delta)$.
There are no $\sigma$-invariant one-forms in this complex. In degree
two the invariant subspace is spanned by the four products
$\xi\wedge\bar\eta$, $\xi,\eta\in\{\alpha,\beta\}$, and by
$\delta\wedge\bar\delta$. The four products are closed, whereas
\[
 d(\delta\wedge\bar\delta)
 =-\alpha\wedge\beta\wedge\bar\delta
   +\delta\wedge\bar\alpha\wedge\bar\beta\ne0.
\]
Computing cohomology in the invariant subcomplex gives
\[
 H^2(F;\mathbb C)^\sigma
 =\mathbb C\langle[\xi\wedge\bar\eta]:
                  \xi,\eta\in\{\alpha,\beta\}\rangle.
\]
Since $D_n^*\alpha=u_n^{-1}\alpha$ and $D_n^*\beta=u_n\beta$,
the eigenvalues on $H^2(F;\mathbb C)^\sigma$ are
$r_n^{-2},r_n^2,u_n/\bar u_n,\bar u_n/u_n$.

We apply Proposition~\ref{prop:cyclic} to the fibre. The sixteen
elliptic curves in the first center form ten orbits under $\sigma$,
and the second center consists of sixteen projective lines. Thus
\[
 H^2(Z;\C)\simeq H^2(F;\C)^\sigma\oplus\C^{10}\oplus\C^{16}.
\]
This decomposition is equivariant: the lift of $D_n$ permutes the
exceptional components at each step, and pullback by the quotient
map commutes with the induced automorphisms. Hence $g_n^*$ permutes
the sums of divisor classes over the orbits. Its eigenvalues on the
last two summands are roots of unity. It follows that
\[
  \operatorname{spr}(g_n^*|_{H^2(Z;\mathbb C)})
  =\operatorname{spr}((g_n^{-1})^*|_{H^2(Z;\mathbb C)})
  =r_n^2.
\]
Here $\operatorname{spr}$ denotes spectral radius. Projection to
$b\bmod\mathbb Z$ is a bundle over $S^1$ with fibre $S^1\times Z$.
Since $H^2(Z;\C)$ is a direct summand of $H^2(S^1\times Z;\C)$,
the monodromy has an eigenvalue of modulus $r_n^2>1$ in degree two. By \cite[Theorem~1.3]{QW18}, $\tilde X_n$ cannot be
homotopy equivalent to a compact K\"ahler manifold.

Finally, the deck transformations corresponding to $i\pi$ and
$\lambda$ act on
$H^2(\C\times Z;\C)\simeq H^2(Z;\C)$ by the identity and $g_n^*$,
respectively. Thus the image of the deck group is the infinite
cyclic group $\langle g_n^*\rangle$.

A homotopy equivalence $\tilde X_n\to\tilde X_m$ lifts to a
homotopy equivalence of the universal covers intertwining the deck
actions via the induced isomorphism of fundamental groups. On second
cohomology the lift therefore conjugates
$\langle g_m^*\rangle$ to $\langle g_n^*\rangle$.
Since a generator maps to a generator, $g_m^*$ is conjugate to
$g_n^*$ or to $(g_n^{-1})^*$. In either case $r_m^2=r_n^2$,
and hence $m=n$.
\end{proof}

\section*{Appendix}

\subsection*{Bott-Chern cohomology of the resolution of the complex
Heisenberg bundle quotient}

We compute the Bott-Chern cohomology of the resolution
$\tilde X\to\hat X=X/\langle\sigma\rangle$ constructed in
Subsection~\ref{subsec:heisenberg-bundle}. Recall that
$Y=Fix_\psi$, where $\psi=\sigma^2$, and $Y'=Fix_{\sigma'}$.
Since both centers have complex codimension two,
Proposition~\ref{prop:cyclic} yields
\[
H_{BC}^{p,q}(\tilde X)\cong
H_{BC}^{p,q}(\hat X)
\oplus H_{BC}^{p-1,q-1}(Y)^\sigma
\oplus H_{BC}^{p-1,q-1}(Y')^{\sigma'}.
\]
Here and below, a group with a negative index is understood to be zero.

\smallskip
\noindent\textit{The orbifold $\hat X$.}
By Subsection~\ref{subsec:heisenberg-bundle}, the classes
$[\alpha\wedge\bar\beta]$, with
$\alpha,\beta\in\{1,\phi^1,\phi^{234},\phi^{1234}\}$,
form a basis of $H_{BC}^{\bullet,\bullet}(\hat X)$.
For ease of reference, we list the generator of each nonzero group
$H_{BC}^{p,q}(\hat X)$ in the corresponding bidegree:
\[
\renewcommand{\arraystretch}{1.35}
\begin{array}{c|ccccc}
p\backslash q & 0 & 1 & 2 & 3 & 4\\ \hline
0 &[1]&[\bar\phi^1]&0&[\overline{\phi^{234}}]
&[\overline{\phi^{1234}}]\\
1 &[\phi^1]&[\phi^{1\bar1}]&0&[\phi^{1\overline{234}}]
&[\phi^{1\overline{1234}}]\\
2 &0&0&0&0&0\\
3 &[\phi^{234}]&[\phi^{234\bar1}]&0&[\phi^{234\overline{234}}]
&[\phi^{234\overline{1234}}]\\
4 &[\phi^{1234}]&[\phi^{1234\bar1}]&0&[\phi^{1234\overline{234}}]
&[\phi^{1234\overline{1234}}]
\end{array}
\]

\smallskip
\noindent\textit{The first center $Y$.}
On each connected component $D$ of $Y$, the restrictions of
$\phi^1$ and $\phi^4$ form a holomorphic coframe. Since $D$ is a
complex torus of dimension two, its Bott-Chern cohomology is the
exterior algebra generated by the classes of these forms and their
complex conjugates. We use the same notation for the forms and
their restrictions to $D$.

Recall that $\sigma$ preserves four of the sixteen components of $Y$
and interchanges the remaining twelve in pairs.
If $D\ne\sigma(D)$, then $\sigma^2|_Y=\mathrm{id}_Y$ gives
\[
H_{BC}^{p,q}(D\sqcup\sigma(D))^\sigma
=\bigl\{(\alpha,(\sigma^{-1})^*\alpha):
\alpha\in H_{BC}^{p,q}(D)\bigr\}
\cong H_{BC}^{p,q}(D).
\]
Thus an invariant class on the pair is uniquely determined by its
restriction to $D$. For instance, the class $[\phi^4]$ on $D$
corresponds to the pair $([\phi^4],-[\phi^4])$.

If $\sigma(D)=D$, then
\[
\sigma^*\phi^1=\phi^1,\qquad \sigma^*\phi^4=-\phi^4.
\]
A monomial is therefore invariant if and only if it contains both
$\phi^4$ and $\bar\phi^4$ or neither of them. Hence, up to complex
conjugation, we obtain
\begin{align*}
H_{BC}^{0,0}(Y)^\sigma
&\cong \C^{10}\otimes\C\langle[1]\rangle,\\
H_{BC}^{1,0}(Y)^\sigma
&\cong \bigl(\C^6\otimes\C\langle[\phi^1],[\phi^4]\rangle\bigr)
\oplus\bigl(\C^4\otimes\C\langle[\phi^1]\rangle\bigr),\\
H_{BC}^{2,0}(Y)^\sigma
&\cong \C^6\otimes\C\langle[\phi^{14}]\rangle,\\
H_{BC}^{1,1}(Y)^\sigma
&\cong \bigl(\C^6\otimes\C\langle[\phi^{1\bar1}],[\phi^{1\bar4}],
[\phi^{4\bar1}],[\phi^{4\bar4}]\rangle\bigr)\\
&\qquad\oplus\bigl(\C^4\otimes\C\langle
[\phi^{1\bar1}],[\phi^{4\bar4}]\rangle\bigr),\\
H_{BC}^{2,1}(Y)^\sigma
&\cong \bigl(\C^6\otimes\C\langle[\phi^{14\bar1}],
[\phi^{14\bar4}]\rangle\bigr)
\oplus\bigl(\C^4\otimes\C\langle[\phi^{14\bar4}]\rangle\bigr),\\
H_{BC}^{2,2}(Y)^\sigma
&\cong \C^{10}\otimes\C\langle[\phi^{14\overline{14}}]\rangle.
\end{align*}
Here the factors $\C^6$ and $\C^4$ correspond to the six pairs of
interchanged tori and the four preserved tori, respectively. In
bidegrees $(0,0)$ and $(2,2)$ each of the ten orbits contributes
one class.

\smallskip
\noindent\textit{The second center $Y'$.}
Since $\sigma'$ fixes $Y'$ pointwise, we have
$H_{BC}^{p,q}(Y')^{\sigma'}=H_{BC}^{p,q}(Y')$. Each of its sixteen
connected components is biholomorphic to
$T^1_\C\times\mathbb{CP}^1$. On each component we denote by
$\phi^1$ and $\omega_{FS}$ the pullbacks of the holomorphic form
$dz_1$ on $T^1_\C$ and of the Fubini--Study form on $\mathbb{CP}^1$,
respectively. Since both factors are K\"ahler, the K\"unneth formula
gives, up to complex conjugation,
\begin{align*}
H_{BC}^{0,0}(Y')&\cong\C^{16}\otimes\C\langle[1]\rangle,\\
H_{BC}^{1,0}(Y')&\cong\C^{16}\otimes\C\langle[\phi^1]\rangle,\\
H_{BC}^{2,0}(Y')&=0,\\
H_{BC}^{1,1}(Y')&\cong\C^{16}\otimes
\C\langle[\phi^{1\bar1}],[\omega_{FS}]\rangle,\\
H_{BC}^{2,1}(Y')&\cong\C^{16}\otimes
\C\langle[\omega_{FS}\wedge\phi^1]\rangle,\\
H_{BC}^{2,2}(Y')&\cong\C^{16}\otimes
\C\langle[\omega_{FS}\wedge\phi^{1\bar1}]\rangle.
\end{align*}

\smallskip
\noindent\textit{The resolution $\tilde X$.}
With rows indexed by $p$ and columns by $q$, the contributions of
the two centers before the shift in bidegree are
\[
\begin{aligned}
\left(\dim_\C H_{BC}^{p,q}(Y)^\sigma\right)_{0\leq p,q\leq2}
&=6\begin{pmatrix}
1&2&1\\
2&4&2\\
1&2&1
\end{pmatrix}
+4\begin{pmatrix}
1&1&0\\
1&2&1\\
0&1&1
\end{pmatrix}
=\begin{pmatrix}
10&16&6\\
16&32&16\\
6&16&10
\end{pmatrix},\\[4pt]
\left(h_{BC}^{p,q}(Y')\right)_{0\leq p,q\leq2}
&=16\begin{pmatrix}
1&1&0\\
1&2&1\\
0&1&1
\end{pmatrix}
=\begin{pmatrix}
16&16&0\\
16&32&16\\
0&16&16
\end{pmatrix}.
\end{aligned}
\]
Each invariant class of bidegree $(p,q)$ on either center contributes to bidegree $(p+1,q+1)$ on $\tilde X$.
For instance,
\[
\begin{aligned}
h_{BC}^{1,1}(\tilde X)&=1+10+16=27,\qquad&
h_{BC}^{2,1}(\tilde X)&=0+16+16=32,\\
h_{BC}^{3,1}(\tilde X)&=1+6+0=7,&
h_{BC}^{2,2}(\tilde X)&=0+32+32=64.
\end{aligned}
\]
We obtain
\[
\left(h_{BC}^{p,q}(\tilde X)\right)_{0\leq p,q\leq4}
=\begin{pmatrix}
1&1&0&1&1\\
1&27&32&7&1\\
0&32&64&32&0\\
1&7&32&27&1\\
1&1&0&1&1
\end{pmatrix}.
\]
Finally, since $\tilde X$ satisfies the $\del\dbar$-Lemma,
\[
h_{\dbar}^{p,q}(\tilde X)=h_{BC}^{p,q}(\tilde X)=h_A^{p,q}(\tilde X),
\qquad
b_k(\tilde X)=\sum_{p+q=k}h_{BC}^{p,q}(\tilde X).
\]
In particular, the Betti numbers of $\tilde X$ are
\[
(b_0,\ldots,b_8)=(1,2,27,66,80,66,27,2,1).
\]
\noindent\textsc{\bf AI Disclosure.} The authors claim full ownership of the ideas of this paper, which were developed in January 2026. ChatGPT (OpenAI) was used by the authors to polish and check some results (Lemma 4.3, Lemma 4.4, and Proposition 5.1), and in the presentation of the paper.
Claude Opus 5.6 (Anthropic) was also used to check the
arguments and to help with the writing. All mathematical content,
including every step of every proof, was independently verified by the authors,
who take full responsibility for both the mathematics and the presentation of
the paper.

\end{document}